\documentclass[11pt]{article}
\usepackage[T1]{fontenc}
\usepackage{lmodern}
\usepackage[margin=0.9in]{geometry}
\usepackage{amsmath,amssymb,amsthm,mathtools}
\usepackage{booktabs,array,longtable,tabularx}
\usepackage{enumitem}
\usepackage{xcolor}
\usepackage{microtype}
\usepackage{fancyhdr}
\usepackage{needspace}
\usepackage[font=small,labelfont=bf]{caption}
\usepackage[colorlinks=true,linkcolor=blue!55!black,urlcolor=blue!55!black,citecolor=blue!55!black]{hyperref}
\hypersetup{
  pdftitle={Smith Remoteness for Exact Slow Nim with Two-Pile Moves and at Most Six Piles},
  pdfsubject={Normal Exact Slow Nim with two-pile moves and at most six piles},
  pdfkeywords={Smith remoteness, Exact Slow Nim, normal play}
}
\definecolor{ink}{HTML}{16384A}
\definecolor{shade}{HTML}{F0F5F7}
\setlist{nosep,topsep=4pt}

\newcommand{\PP}{\mathcal P}
\newcommand{\NN}{\mathcal N}
\newcommand{\ev}{\operatorname{ev}}
\newcommand{\od}{\operatorname{od}}
\newtheorem{theorem}{Theorem}
\newtheorem{proposition}[theorem]{Proposition}
\newtheorem{lemma}[theorem]{Lemma}
\newtheorem{corollary}[theorem]{Corollary}
\title{\bfseries Smith Remoteness for Exact Slow Nim\\
  with Two-Pile Moves and at Most Six Piles}
\author{%
  \textbf{Vladimir Gurvich}\\[2pt]
  {\small\it National Research University Higher School of Economics (HSE), Moscow, Russia and}%
  \\[2pt]
  {\small\it RUTCOR, Rutgers University, Piscataway, NJ, United States}\\[2pt]
  \texttt{vgurvich@hse.ru}, \texttt{vladimir.gurvich@gmail.com}
  \vspace{10pt}
  \and
  \textbf{Mariya Naumova} (Corresponding author)\\[2pt]
  {\small\it Rutgers Business School, Rutgers University, Piscataway, NJ, United States}\\[2pt]
  \texttt{mnaumova@business.rutgers.edu}
}
\date{}

\begin{document}
\maketitle
\vspace{-1.3em}

\begin{abstract}
We characterize the Smith remoteness function 
of the Exact Slow Nim$(n,k)$ with $k=2$,  
in which every move removes
one token from each of exactly two nonempty piles,  
under the normal convention. For $n = 3,4,5,6$  
we give an explicit formula obtained by rounding
a minimum of elementary expressions to the parity prescribed by the
position's outcome. 
The six-pile expression contains a correction term
that is needed even for positions with very small pile sizes. 
We explain the role of this correction, 
and give worked examples that distinguish optimal duration 
from the longest possible legal play. 
For $n=4$ and $5$, we also prove the previously conjectured characterization. 
The complete proof of the remoteness formula uses 
the characterization of P-positions 
proven earlier by Chikin, Gurvich, Knop, Paterson, and Vyalyi. 

\end{abstract}

\section{Introduction and related work}
\label{sec:literature}

Exact Slow Nim is played with $n$ piles of tokens and a fixed move size
$k$: a move removes one token from each of exactly $k$ distinct nonempty
piles, and a player who has no legal move loses under the normal
convention. This paper concerns the case $k=2$ with at most six piles.
Smith remoteness \cite{Smith} records the duration of play when winning
takes priority and, subject to that outcome, the player who can force a
win seeks to finish as quickly as possible while the other player seeks
to delay defeat. Determining this duration therefore requires more
information than identifying the winning and losing positions, 
which are called the N- and P-positions and 
have odd and even remoteness, respectively.\footnote{Also, P-positions have the Sprague-Grundy (SG) value 0.}

\medskip 

The game of Exact Slow Nim was introduced in \cite{GHHC}; see also \cite{GH}.\footnote{Also, in these papers the game Moore's Slow Nim was introduced,   
in which a move reduces by 1 at least 1 and at most $k$ piles; see Moore \cite{M10}. 
Both the normal amd mis\`ere conventions were considered.}  
Two cases, $n=k+1$  and  $k=2, n \leq 6$,  are tractable  
while for $(n,k) = (7,2)$ and $(5,3)$  already the P-positions look chaotic. 

In \cite{GMMV}, the remoteness in case  $n=k+1$ was  
characterized and computed in polynomial time.\footnote{ 
In \cite{GN26}, the SG function of this game was characterized.  
Partial results for its mis\`ere version were obtained in \cite{GMMN}.}
The authors introduced an M-rule  
showing an optimal Smith move in every position. 
Interestingly, this rule is very simple, 
while an explicit formula for the P-positions  
(whose remoteness is even) is much more complicated. 
Then, 
in \cite{GN} a more general GM-rule was suggested 
that can be applied for all $(n,k)$ and 
has also applications beyond game theory. 
In case $n=k+1$ (in particular, for Nim(3,2)), 
the GM-rule turns into the M-rule and 
gives a Smith optimal move in every position, 
but in other cases corrections are needed for some positions.\footnote{Although they are sparse.}
Explicit formulas for such corrections were found computationally
in \cite{GMN}  for $k=2$ and $n=4,5$.
Section~2 of that paper leaves
the proposed formulas 
unproved. 
The value formulas established in the present paper 
give a direct comparison with those patterns: 
for positions with at least $n-2$ even entries, 
we prove that the two stated families are exactly the exceptions, 
determine the remoteness before and after the proposed move, 
and exhibit an optimal alternative. 
This comparison also distinguishes a move that preserves a forced 
win from one that achieves the optimal Smith duration. 
According to \cite{GMMV}, the M-rule requires no exceptions in case 
$n = k+1$, in particular, for (3,2).

For six piles, we extend this comparison to every nonterminal position
after specifying the GM-rule when fewer than four entries are even.
On the invariant domain with at least four even entries, the exceptions
form seven explicit families, each with a Smith-optimal replacement
move. On the remaining domain, a complete classification is given by
parity words and elementary inequalities. The six-pile classification
also recovers the earlier four- and five-pile families by adding zero
piles, making the connection between the two results explicit.

Case $k=2$ was also considered in \cite{GHHC}, 
where a formula for the SG function was given for 
$n=3$ and 4, for both normal and mis\`ere conventions.\footnote{Still, no polynomial algorithm computing the SG function for $n=5,6$ is known.}
These results were further developed in \cite{DH}.

In \cite{CGKPV}, the P-positions for $k=2$ and $n = 6$ 
were characterized. 
The outcome theorem is the game-specific input to our proof, and
Section~\ref{sec:outcomes} restates it in a form that uses the same
quantities as the remoteness formula. 

Obviously, for $k < n' < n$ with a fixed  $k$, 
the $(n',k)$ Nim is a subgame of the $(n,k)$ Nim, 
in which $n-n'$ piles are already empty. 
In particular, $(3,2), (4,2)$, and $(5,2)$ Nims 
are subgames of the $(6,2)$ Nim. 
Note also that each move reduces the total 
number of tokens $N$ exactly by  $k$. 
Hence, $N \pmod k$  is an invariant. 
In other words, the $(n,k)$ Nim is partitioned 
into  $k$ pairwise disjoint Nim games, 
according to the values of  $N \pmod k$.  
In 
\cite{CGKPV}, Theorem 1 gives a very simple and elegant formula 
for the P-positions of Nim (6,2) in case of even $N$, 
while a more complicated one, for odd $N$, is given by Theorem 2. 
In the last case the Lean verifier 
detected a gap in the case analysis. 
Here we close this gap and generalize the results.  

\medskip 

Our main result is an explicit formula for Smith remoteness for every
normal-play position with two-pile moves and at most six piles, with no
bound on the nonnegative pile sizes. We give a unified six-coordinate
expression (obtain the smaller cases by inserting zero piles) and prove
that It 
satisfies both the minimum recurrence at winning
positions and the maximum recurrence at losing positions. The six-pile
expression contains an essential parity-dependent correction, whose role
is illustrated by the worked examples. The resulting value formula also
provides an optimal move for any position in this range ($k=2$, $n\leq6$)
by inspecting at most fifteen legal coordinate pairs.

Section~\ref{sec:definitions} gives the rules and the definition of
Smith remoteness, and Section~\ref{sec:formula} states the explicit
formula. The outcome test and worked examples follow in
Sections~\ref{sec:outcomes} and~\ref{sec:examples}.
Section~\ref{sec:comparison} proves the comparison with the earlier
four- and five-pile exception formulas. Section~\ref{sec:gm-six}
extends that comparison to a complete six-pile GM-exception
classification for the specified rule. Section~\ref{sec:proof-guide}
explains the structure of the main argument, and
Section~\ref{sec:r6-human-proof} gives the complete six-pile proof.

\section{The game and the meaning of Smith remoteness}
\label{sec:definitions}

\subsection{Rules, terminal positions, and outcomes}

A position of Exact Slow Nim with two-pile moves is a vector
\[
  x=(x_1,\ldots,x_n)\in\mathbb Z_{\geq0}^{\,n},
\]
whose coordinates are the numbers of tokens in the piles. A legal move
chooses two distinct indices $i$ and $j$ for which $x_i$ and $x_j$ are
positive, and subtracts one from both selected coordinates. Throughout
this paper we use the normal convention: the player whose turn it is to
move loses if no legal move is available. Consequently, a position is
terminal as soon as at most one pile remains nonempty, even if that
remaining pile contains many tokens.

The identities of the piles do not affect the game, so we generally present
positions in nondecreasing order and sort again after making a move.
Sorting is only a convenient way to represent a position; it does not
constitute an additional move or change the available choices. Zero
coordinates can likewise be added or deleted without affecting play,
because an empty pile can never be selected. This observation will allow
us to obtain all the formulas for fewer than six piles from a single
six-coordinate theorem.

We call a position a $P$-position if the player about to move loses when
both players play optimally, and an $N$-position if that player can force
a win. The letters may be read as referring to the \emph{previous} player
and the \emph{next} player, respectively. Every terminal position is $P$;
every move from a nonterminal $P$-position leads to an $N$-position; and
every $N$-position has at least one move to a $P$-position. These statements
also give a recursive definition of the two classes, since each move
reduces the total number of tokens by two and infinite play is therefore
impossible. We write $x\to y$ when $y$ is a legal option of $x$.

\subsection{Optimal outcome first, optimal duration second}

Smith remoteness \cite{Smith} records the duration of play under a specific secondary
preference: a player who can force a win wants to do so as quickly as
possible, whereas a player who cannot avoid defeat wants to postpone it
for as long as possible. The preference for winning comes first. In
particular, an optimal player at an $N$-position chooses among the moves
that preserve a forced win, even if a losing move would end the game sooner.
This interpretation leads to the recurrence
\begin{equation}
R(x)=
\begin{cases}
0,&x\text{ is terminal},\\[2pt]
1+\displaystyle\min_{\substack{x\to y\\y\in\PP}}R(y),
  &x\in\NN,\\[8pt]
1+\displaystyle\max_{x\to y}R(y),
  &x\in\PP\text{ and }x\text{ is nonterminal}.
\end{cases}
\label{eq:smith-definition}
\end{equation}
The minimum in the second line is taken only over winning choices, namely
moves to $P$-positions. The maximum in the third line is taken over every
legal option, because no move from a $P$-position can avoid eventual
defeat against an optimal opponent. A modern treatment of this function
and its interpretation for Exact Slow Nim appears in \cite{GMMV}.

The recurrence determines one nonnegative integer at each position.
Indeed, the values at terminal positions are prescribed, and every
nonterminal value depends only on positions with fewer tokens. It also
implies the useful equivalence
\begin{equation}
 x\in\PP\quad\Longleftrightarrow\quad R(x)\text{ is even}.
 \label{eq:outcome-parity}
\end{equation}
To verify this, start with the even value zero at a terminal position.
At an $N$-position, each option used by the minimum is $P$ and therefore
has even remoteness, so adding one gives an odd value. At a nonterminal
$P$-position, every option is $N$ and has odd remoteness, so adding one to
their maximum gives an even value. Induction on the total number of tokens
completes the argument.

The parity statement determines which player wins, but it does not by
itself determine the number of moves. The central question in this paper
is therefore to find the entire integer $R(x)$, using an explicit outcome
test together with a formula whose evaluation does not require searching
through all continuations.

\subsection{Why remoteness is not simply a longest-play calculation}

If
\[
 S(x)=\sum_{i=1}^n x_i,
 \qquad H(x)=\left\lfloor\frac{S(x)}2\right\rfloor,
\]
then every legal play has length at most $H(x)$, because each move removes
two tokens. Equality need not hold, since the game can stop with tokens
left in one pile. More significantly, even when a play of length $H(x)$
exists, Smith-optimal play need not have that length: the player who can
force the win may be able to finish sooner.

For example, from $(1,1,1,3)$ it is possible to make three legal moves by
pairing the largest pile successively with each of the three one-token
piles. Nevertheless, its Smith remoteness is two. The explanation is that
the winning player need not cooperate with a continuation of length three;
the recurrence in \eqref{eq:smith-definition} gives that player the option
to finish earlier. We return to this position in
Section~\ref{subsec:example-four}. This distinction is also important when
interpreting the additional expressions in the formula below: they
describe the duration forced by optimal play, and are not asserted to
bound the length of every arbitrary play.

\section{The explicit remoteness formula}
\label{sec:formula}

\subsection{A formula for each of the four games}

Let $0\leq x_1\leq\cdots\leq x_n$, where $n\in\{3,4,5,6\}$, and let
\[
 S=\sum_{i=1}^n x_i,\qquad
 H=\left\lfloor\frac S2\right\rfloor,\qquad
 \nu(x)=
 \begin{cases}
 0,&x\in\PP,\\
 1,&x\in\NN.
 \end{cases}
\]
The outcome indicator $\nu$ is obtained by the explicit test in
Section~\ref{sec:outcomes}. Thus its appearance in the theorem does not
make the formula recursive or assume that the remoteness is already known.

\begin{theorem}[Smith remoteness for three through six piles]
\label{thm:main}
\label{thm:main-remoteness}
For a sorted position, define
\begin{align}
B_3&=\min\bigl(H,x_1+x_2\bigr),\label{eq:B3}\\
B_4&=\min\bigl(H,x_2+x_3\bigr),\label{eq:B4}\\
B_5&=\min\bigl(H,x_1+x_3+x_4\bigr),\label{eq:B5}\\
B_6&=\min\Bigl(H,x_2+x_4+x_5+
       \max\bigl(0,x_1+x_4-x_5-\epsilon\bigr)\Bigr),
       \qquad \epsilon=(x_4-x_3)\bmod2.\label{eq:B6}
\end{align}
Then, for each $n\in\{3,4,5,6\}$,
\begin{equation}
\displaystyle
 R_n(x)=B_n-\bigl((B_n-\nu(x))\bmod2\bigr).
\label{eq:main-formula}
\end{equation}
Every residue modulo two is taken in $\{0,1\}$, and the assertion holds
for arbitrary nonnegative pile sizes, including positions with empty
piles.
\end{theorem}

The final operation in \eqref{eq:main-formula} has a simple interpretation.
At a $P$-position, retain $B_n$ if it is even and subtract one if it is odd;
at an $N$-position, retain $B_n$ if it is odd and subtract one if it is
even. Equivalently, $R_n(x)$ is the greatest integer not exceeding $B_n$
whose parity agrees with \eqref{eq:outcome-parity}. The only possible
rounding loss is one move. The substantive part of the theorem is that
the expressions $B_n$, together with this parity requirement, capture
both players' optimal choices exactly.

\subsection{The unified six-coordinate form and its correction term}

For the proof and for a single implementation, it is convenient to use
six sorted coordinates
\[
 0\leq a\leq b\leq c\leq d\leq e\leq f.
\]
Set
\begin{equation}
\epsilon=(d-c)\bmod2,\qquad
C=\max\bigl(b+d+e,\ a+b+2d-\epsilon\bigr),\qquad
B=\min(H,C).
\label{eq:unified-C}
\end{equation}
We call $C$ the \emph{strategic threshold}.
The six-pile theorem then says that $R=B-((B-\nu)\bmod2)$. The equivalence
between this form and \eqref{eq:B6} follows from the identity
\begin{equation}
C=b+d+e+\max(0,a+d-e-\epsilon).
\label{eq:correction}
\end{equation}
The first expression in the maximum defining $C$ is the uncorrected
quantity $b+d+e$. The second expression becomes relevant precisely when
$a+d-e$ is greater than the parity value $\epsilon$, in which case the
correction in \eqref{eq:correction} is positive.

Both the comparison and the parity adjustment are essential. Omitting
the correction can underestimate the optimal duration, while omitting
the final rounding can give a duration of the wrong parity for the
position's outcome. The examples in Section~\ref{sec:examples} exhibit
these two effects separately. The proof in Section~\ref{sec:r6-human-proof}
also explains why the gap $d-c$, rather than an unrelated parity
condition, occurs in the correction: decrementing one of these two
coordinates changes the relevant affine expression differently from
decrementing both.

We use the strategic threshold $C$ in the formula, without
interpreting it as the length of a longest legal play. In particular,
$C$ can increase under some legal moves from $N$-positions, and no
global monotonicity assertion for $C$ is needed. What the proof establishes
is the more precise statement that the parity-rounded minimum of $H$
and $C$ satisfies the two distinct optimality conditions in
\eqref{eq:smith-definition}.

\subsection{How zero piles give the smaller formulas}

Adding leading zeros preserves the entire game from a position, since
those coordinates never participate in a legal move. In particular it
preserves the outcome, all possible continuations, and the value of
Smith remoteness. We can therefore substitute zero coordinates directly
into the six-pile formula.

For five piles, the six-coordinate vector is
\[
 (a,b,c,d,e,f)=(0,x_1,x_2,x_3,x_4,x_5).
\]
The first branch of $C$ is $x_1+x_3+x_4$, and its second branch is
$x_1+2x_3-\epsilon$. Since $x_3\leq x_4$ and $\epsilon\geq0$, the
second branch is no larger than the first, giving exactly the expression
in \eqref{eq:B5}.

For four piles, the padded vector is $(0,0,x_1,x_2,x_3,x_4)$. Its two
branches are $x_2+x_3$ and $2x_2-\epsilon$, and the first again dominates
because $x_2\leq x_3$. For three piles, the padded vector is
$(0,0,0,x_1,x_2,x_3)$, with branches $x_1+x_2$ and
$2x_1-\epsilon$; the same comparison gives \eqref{eq:B3}.
Thus a proof for six piles establishes all four cases at once, without
separate assumptions about positive coordinates.

The same convention also handles the trivial smaller boundaries.
With exactly two nonempty piles of sizes $u\leq v$, every move is forced
and the game lasts exactly $u$ moves, so $R=u$. With fewer than two
nonempty piles there is no move and $R=0$.

\subsection{Obtaining a move that is optimal for Smith remoteness}
\label{subsec:optimal-move}

At a nonterminal position, at least one legal option satisfies
\begin{equation}
 R(y)=R(x)-1.
 \label{eq:optimal-move}
\end{equation}
When $x$ is $N$, such an option has even remoteness, hence is $P$, and
attains the minimum in \eqref{eq:smith-definition}. When $x$ is $P$, it
has odd remoteness and attains the maximum. Therefore the same numerical
condition identifies an optimal choice for either player, even though
the winner is minimizing duration and the loser is maximizing it.

An explicit move can consequently be found by inspecting all legal pairs,
sorting each successor, and applying the formula to it. There are at most
$\binom62=15$ candidate pairs. For fixed $n\leq6$, both the value
calculation and this move selection require a bounded number of additions,
comparisons, and parity operations; in the usual bit model, the cost of
these operations depends on the binary lengths of the input integers.
The calculation does not grow with the number of reachable positions.

\section{The outcome test used by the formula}
\label{sec:outcomes}

\subsection{The published six-pile characterization}

The outcome input to Theorem~\ref{thm:main} is the characterization proved
in \cite[Theorems~1--2]{CGKPV}. For a sorted vector
$x=(a,b,c,d,e,f)$, define
\begin{align*}
E&:\quad b-a\equiv d-c\equiv e-d-a\equiv0\pmod2,\\
F&:\quad d-c\equiv0\pmod2,\\
K&:\quad S\equiv1\pmod4,\\
r&=a+d-e,\qquad
s=a-b+c-d-e+f,\qquad
u=s-2r+1,\qquad T=\min(s,u).
\end{align*}
When a condition such as $E$ is used in a set expression, the same symbol
denotes the set of positions satisfying that condition; in particular,
$x\in E$ means that all three displayed congruences hold.

\begin{proposition}[Published outcome classification]
\label{prop:published-outcome}
If $S$ is even, then $x$ is $P$ precisely when $E$ holds. If $S$ is odd,
the characterization is
\begin{equation}
x\in\PP\quad\Longleftrightarrow\quad
(T>0\ \text{and }E)
\ \text{or }(T=0\ \text{and }F\ \text{and }K)
\ \text{or }(T<0\ \text{and }K).
\label{eq:published-outcome}
\end{equation}
\end{proposition}
The equality case $T=0$ is a separate part of the theorem and should not
be absorbed into either strict inequality without checking $F$.

\subsection{A form using the strategic threshold}

For calculation, it is useful to express the outcome test through the strategic threshold $C$ already defined in \eqref{eq:unified-C}.

\begin{corollary}[Outcome test in terms of the strategic threshold]
\label{cor:compact-outcome}
For a sorted six-pile position, the equivalent rule is
\begin{equation}
x\in\PP\quad\Longleftrightarrow\quad
\begin{cases}
S\equiv1\pmod4,&S\text{ is odd and }C>H,\\
E,&\text{otherwise}.
\end{cases}
\label{eq:compact-outcome}
\end{equation}
\end{corollary}
The two lines are alternatives: first check whether $S$ is odd and the
strict inequality $C>H$ holds, and use the congruence in that case;
otherwise use the three parity conditions collected in $E$. In
particular, the boundary $C=H$ belongs to the second line.

\begin{proof}
Since $S-2(b+d+e)=s$, equation
\eqref{eq:correction} gives
\begin{equation}
 S-2C=\min\bigl(s,\ s-2r+2\epsilon\bigr).
 \label{eq:outcome-identity}
\end{equation}
When $S$ is odd, the condition $C>H$ is equivalent to $S-2C<0$.
If $\epsilon=0$, this is equivalent to $T\leq0$, and the original
boundary condition $F$ is automatically true. If $\epsilon=1$, it is
equivalent to $T<0$; at $T=0$, both $F$ and $E$ are false, so the
second line of \eqref{eq:compact-outcome} still gives the correct answer.
In the remaining odd-total region, the published test reduces to $E$.
For even $S$ it is already $E$, completing the verification.
\end{proof}

For convenience, after adding leading zeros the condition $E$ can be
written directly in the original coordinates as follows:
\Needspace{12\baselineskip}
\begin{center}
\captionsetup{hypcap=false}
\captionof{table}{The parity condition used when the odd-total alternative
in \eqref{eq:compact-outcome} does not apply.}
\label{tab:outcome-parities}
\begin{tabularx}{\linewidth}{@{}cX@{}}
\toprule
Number of piles & The parity condition $E$ after adding leading zeros\\
\midrule
3 & $x_1$ and $x_2$ are both even.\\
4 & $x_2-x_1$ and $x_3-x_2$ are both even.\\
5 & $x_1$ is even, and $x_2,x_3,x_4$ all have the same parity.\\
6 & $x_2-x_1$, $x_4-x_3$, and $x_5-x_4-x_1$ are all even.\\
\bottomrule
\end{tabularx}
\end{center}
In each row of Table~\ref{tab:outcome-parities}, use the parity condition
together with the two-branch rule
in \eqref{eq:compact-outcome}, taking $C$ to be the corresponding
non-$H$ expression in \eqref{eq:B3}--\eqref{eq:B6}. The table is a
convenient restatement of the cited outcome theorem; the additional
claim proved in this paper is the exact duration supplied by
\eqref{eq:main-formula}.

\section{Worked examples and interpretation}
\label{sec:examples}

The examples below illustrate how the formula reflects the available
choices during play. They explain the odd-total outcome rule, the difference
between optimal duration and longest play, the effects of rounding and the
six-pile correction, and the exceptional boundary used in the proof. Every
tuple displayed in the paper is sorted, although a move is described by
the indices of the coordinates before it is made.

\subsection{Three piles: the odd-total rule determines the outcome}

Consider $x=(2,3,4)$. We have $S=9$, $H=4$, and
$C=x_1+x_2=5$, so $B_3=4$. Because $S$ is odd and $C>H$, the first
line of \eqref{eq:compact-outcome} applies. The congruence
$9\equiv1\pmod4$ makes this a $P$-position, even though its first two
coordinates are not both even. The prescribed remoteness is therefore
\[
 R_3(2,3,4)=4.
\]
This example explains why a parity condition on the individual piles
alone is insufficient for the general outcome calculation.

One choice that is optimal for Smith remoteness decreases the first and third piles,
obtaining $(1,3,3)$. At that position, $S=7$, $H=3$, and $C=4$,
so the odd-total rule gives an $N$-position with remoteness three.
The move therefore decreases remoteness by one, as required by
\eqref{eq:optimal-move}. Since the original position was $P$, this is a
move that delays defeat for as long as possible against an optimal
opponent.

\subsection{Four piles: a legal play can be longer than Smith play}
\label{subsec:example-four}

For $x=(1,1,1,3)$, the total bound is $H=3$, whereas
$C=x_2+x_3=2$. The total is even, and the two differences
$x_2-x_1$ and $x_3-x_2$ are both zero, so the position is $P$.
It follows that
\[
 B_4=2,\qquad R_4(1,1,1,3)=2.
\]
There are only two types of move, up to symmetry. Decreasing two of the
one-token piles gives $(0,0,1,3)$, from which the next move ends the game.
Decreasing a single one-token pile and the largest pile gives $(0,1,1,2)$,
from which the opponent can decrease the two one-token piles and again
end the game immediately.

If both players instead keep pairing a one-token pile with the largest
pile, the game lasts three moves. Such a continuation is legal, but the
second player would pass up an immediate win in order to follow it.
This is why $H$ can be attainable as a play length while the Smith value
is the smaller number two, and why $C$ should not be described as a
universal upper bound on arbitrary play.

\subsection{Five piles: the final parity rounding removes one move}

Take $x=(1,2,3,4,7)$. Here
\[
 S=17,\qquad H=8,\qquad C=x_1+x_3+x_4=8,\qquad B_5=8.
\]
Although $S\equiv1\pmod4$, the special odd-total rule requires $C>H$,
and equality does not meet that condition. We must therefore use $E$,
which fails because $x_1=1$ is odd. The position is $N$, so the even
candidate value eight is rounded down to the odd value
\[
 R_5(1,2,3,4,7)=7.
\]
This computation illustrates both the strict boundary in the outcome
test and the necessity of the final rounding operation.

Decreasing piles one and three gives $y=(0,2,2,4,7)$. For this successor,
$S(y)=15$, $H(y)=7$, and $C(y)=6$. Its first coordinate is even, and
its second, third, and fourth coordinates are all even, so $y$ is $P$
with remoteness six. Thus the displayed move preserves the forced win
and finishes as quickly as possible against the opponent's best delay.

\subsection{Six piles: the correction can change the answer by two}
\label{subsec:example-correction}

Now consider
\[
 x=(2,2,2,2,2,10).
\]
The total is twenty, hence $H=10$, and the gap $d-c$ is zero, hence
$\epsilon=0$. The two branches of $C$ are
\[
 b+d+e=6,\qquad a+b+2d-\epsilon=8.
\]
Therefore $C=8$ and $B_6=8$. All three congruences in $E$ hold, so
the position is $P$ and
\[
 R_6(2,2,2,2,2,10)=8.
\]
Using only the uncorrected branch $b+d+e$ would give six, which is
incorrect. The correction in this example is
$a+d-e-\epsilon=2$, and its contribution survives the final parity
rounding.

An optimal delaying move decreases the first and sixth piles and gives
the sorted successor $(1,2,2,2,2,9)$, whose total bound is nine and
whose strategic threshold is seven. The even-total outcome test makes
this successor $N$, with remoteness seven. This supplies a direct check that the
value eight can be attained in the Smith recurrence.

\subsection{Six piles: the parity inside the correction also matters}

The position $x=(3,4,4,5,5,13)$ illustrates why the correction itself
contains a parity term. Its total is $34$, so $H=17$, while
\[
 \epsilon=(5-4)\bmod2=1,\qquad
 b+d+e=14,\qquad a+d-e=3.
\]
The strategic threshold is therefore $C=14+(3-1)=16$. The even-total
outcome test fails, so the position is $N$ and the candidate sixteen
must be rounded down:
\[
 R_6(3,4,4,5,5,13)=15.
\]
If the correction were omitted altogether, the formula would incorrectly
give thirteen. If the correction were retained but its $\epsilon$ term
were omitted, the candidate would instead become seventeen, again giving
the wrong answer. Thus the correction is not simply the positive part of
$a+d-e$; its parity adjustment has a direct effect on the value.

Decreasing piles two and four gives $(3,3,4,4,5,13)$, which satisfies
$E$ and has strategic threshold fourteen. It is therefore a $P$-position
of remoteness fourteen, confirming an optimal winning move from the
original position.

\subsection{Six piles: the total-token bound can cut off the correction}

For $x=(2,3,4,4,4,8)$, the same calculation gives
\[
 H=12,\qquad \epsilon=0,\qquad
 b+d+e=11,\qquad a+b+2d-\epsilon=13.
\]
The correction raises $C$ to thirteen, but the minimum with $H$ gives
$B_6=12$. Because $S=25$ is odd, $C>H$, and
$25\equiv1\pmod4$, the outcome is $P$. Accordingly,
\[
 R_6(2,3,4,4,4,8)=12.
\]
The formula therefore uses the correction and the total bound for
different purposes: the correction first identifies the relevant
strategic threshold, and the total bound then prevents the answer
from exceeding the number of available pairs of tokens.

\subsection{Six piles: an exceptional boundary crossing}
\label{subsec:example-crossing}

The boundary that appears in Lemma~\ref{lem:r6-crossing} can already be
seen in the small position
\[
 x=(1,2,2,3,3,6).
\]
Its total is $S=17$, and the two branches of the strategic threshold both equal
eight, so $H=C=8$. The outcome is determined by $E$ because the strict
inequality $C>H$ fails; since $b-a=1$, the condition $E$ is false and
the position is $N$. The formula therefore gives $R_6(x)=7$.

To relate this computation to the proof, let
$r=a+d-e$ and $h=H-(b+d+e)$. In this example,
\[
 r=1,\qquad h=0,\qquad \epsilon=1,
\]
so $h=r-1\geq0$. These are precisely the conditions defining the
exceptional boundary $\mathcal W$ in \eqref{eq:r6-regionW}.
Decreasing the second and fourth piles gives the legal sorted successor
\[
 x'=(1,1,2,2,3,6).
\]
For this successor, $H'=7$ and $C'=6$, and all three congruences in
$E$ hold. Thus $x'$ is $P$ and $R_6(x')=6$, confirming that the move
attains the required decrease in remoteness. Moreover,
\[
 H'-C'=1.
\]
This last equality is the exceptional line of the crossing lemma:
the successor's strategic threshold is one below its token bound. The example
therefore shows how the boundary correction enters an actual optimal
move, in addition to its role in the formula for the source position.

\subsection{Empty piles and very large unused reserves}
\label{subsec:example-saturation}

For a terminal vector such as $(0,0,0,17)$, the four-pile expression has
$C=0$, so it correctly gives $R=0$ despite the nonzero total. For
$(0,0,3,10)$, only the last two piles can be selected, and precisely three
moves are possible; the formula gives $B_4=3$ and $R=3$.
Increasing the last coordinate from ten to a much larger integer does
not change this forced duration.

The six-pile example in Section~\ref{subsec:example-correction} gives a
less trivial instance of the same saturation effect. For every integer
$m\geq6$, the position $(2,2,2,2,2,m)$ has
$C=8$ and $H=\lfloor(10+m)/2\rfloor\geq8$. Since $C\leq H$, its
outcome is determined by $E$, which holds throughout the family. Hence
\[
 R_6(2,2,2,2,2,m)=8\qquad(m\geq6).
\]
The threshold six is sharp: when $m=5$, the total is fifteen, so
$H=7<C=8$, and the odd-total outcome rule makes the position $N$ with
remoteness seven. Thus six is exactly the value from which further
increases of the final pile leave the optimal duration unchanged.

\section{Comparison with the earlier remoteness results}
\label{sec:comparison}

\subsection{The GM-rule for arbitrary $(n,k)$ and its applications}
\label{sec:gm-six}

Given $n$ and $k$ such that $1 < k < n$  and 
\[
 x=(x_1,\dots, x_n),\qquad 0\leq x_1 \leq \dots \leq x_n.
\]

{\bf GM-rule:} 
If at least $n-k$ entries are even, GM retains the $n-k$ smallest even
entries and decreases the other $k$. If fewer than $n-k$ entries are
even, it retains all even entries and completes the $n-k$ retained
entries with the largest odd entries.\footnote{This is the completion specified
in \cite[Section~4]{GMMV}; the formulation in
\cite[Section~2.1]{GMN} permits other choices of the additional retained
entries. Every assertion below 
refers to the completion just fixed.} 
At a tie, the retained entries
are chosen from the rightmost indices. 

The GM-rule was introduced in \cite{GN}.\footnote{In fact, a more general one, including one more parameter $\ell \geq 2$. 
In the present paper we restrict ourselves by $\ell = 2$.}
In \cite{GMN} it was applied to $(n,k) = (4,2)$ and (5,2). 
In case $n=k+1$  it turns into the M-rule, which was introduced earlier in \cite{GMMV}; 
see Introduction. 

\subsection{The number of piles $n = 3,4,5$}
For three piles, the present formula agrees with the $n=k+1$
remoteness theorem from 
\cite{GMMV}. The  M-rule keeps a smallest even pile if one exists,
and otherwise keeps a largest pile; the other two piles are
decreased. The corresponding move reduces remoteness by one.
Both descriptions therefore give the same function, characterized
by the Smith recurrence.

The four- and five-pile formulas also allow a precise comparison
with the computational exception patterns in \cite[Section~2]{GMN}.
Here the \emph{GM-move} keeps the $n-2$ smallest even piles and
decreases the other two. We restrict attention to nonterminal
positions with at least $n-2$ even entries, so these retained piles
exist. Among equal even entries at the selection boundary, retain
the entries with larger indices. Thus the decremented entries form
initial segments of their equal-value blocks, and the successor
is already sorted. A nonterminal position has at most $n-2$ zero
entries, all of which are retained among the smallest even piles, so
both decremented entries are positive and the move is legal.

\begin{proposition}[The four- and five-pile GM-exceptions]
\label{prop:gm-comparison}
For $n=4$ or $5$, the GM-move reduces Smith remoteness by one
at every nonterminal sorted position with at least $n-2$ even
entries, except precisely the following families:
\begin{align*}
 n=4:\quad
 x&=(2a+1,2b,2c,m),
 &0\leq a<b\leq c,\quad m\geq M_4=2(b+c-a),\\
 n=5:\quad
 x&=(2a,2b+1,2c,2d,m),
 &0\leq a\leq b<c\leq d,\quad m\geq M_5=2(a+c+d-b).
\end{align*}
Let $C_4=2(b+c)$ and $C_5=2(a+c+d)$ in these families.
If $y$ is the GM-successor, then
\[
 R(x)=C_n-1,\qquad
 R(y)=
 \begin{cases}
 C_n-1,&m=M_n,\\
 C_n,&m>M_n.
 \end{cases}
\]
An optimal move decreases piles $2,3$ for $n=4$, and piles
$3,4$ for $n=5$, where indices refer to the displayed sorted
vectors. Its successor has remoteness $C_n-2$.
\end{proposition}

\begin{proof}
We derive both the listed values and the completeness assertion 
from Theorem~\ref{thm:main-remoteness} and its outcome test. (Throughout this proposition and proof, $a,b,c,d$ denote nonnegative
integer parameters rather than six-pile coordinates.)
For a sorted position of either size, set
\[
 \iota=n-3,\qquad
 C=\sum_{i\notin\{\iota,n\}}x_i,
 \qquad H=\left\lfloor\frac12\sum_i x_i\right\rfloor.
\]
Thus $C=x_2+x_3$ for four piles and $C=x_1+x_3+x_4$
for five. Let $o$ be the number of odd entries; by hypothesis
$o\in\{0,1,2\}$. Let $\operatorname{ev}(u)$ and
$\operatorname{od}(u)$ be the greatest even and odd integers,
respectively, not exceeding an integer $u$.

If the GM-move selects $\delta$ indices contributing to $C$,
then its sorted successor has
\[
 H'=H-1,\qquad C'=C-\delta,\qquad 0\leq\delta\leq2.
\]
The tie convention just specified is needed here: it permits
these changes to be calculated at the selected indices without
subsequent reordering.

\paragraph{No odd entries.}
The source is $P$, the GM-move decreases two largest piles,
and its successor has exactly two odd entries and is $N$.
Consequently,
\[
 R(x)=\operatorname{ev}(\min(H,C)),\qquad
 R(y)=\operatorname{od}(\min(H-1,C-\delta)).
\]
Since $C$ is even, $\delta=0$ or $1$ gives $R(y)=R(x)-1$.
If $\delta=2$, the tie convention forces
$x_1<x_2=x_3=x_4=v$ for four piles, or
$x_2<x_3=x_4=x_5=v$ for five. In these two cases,
respectively,
\[
 C-H=\frac{v-x_1}{2}\geq1,
 \qquad
 C-H=\frac{x_1-x_2+v}{2}\geq1.
\]
Hence the minima are $H$ and $H-1$, and again the required
decrease is one.

\paragraph{Two odd entries.}
The GM-move decreases both odd piles, leaving an all-even
successor. The source is therefore $N$, and
\[
 R(x)=\operatorname{od}(\min(H,C)),\qquad
 R(y)=\operatorname{ev}(\min(H-1,C-\delta)),
 \qquad C\equiv\delta\pmod2.
\]
Substitution for $\delta=1,2$ gives $R(y)=R(x)-1$.
For $\delta=0$, the same equality holds when $H\leq C$;
when $H\geq C+1$, it instead gives
$R(x)=C-1$ and $R(y)=C$.
Here $\delta=0$ means that the two odd entries have indices
$\iota,n$. The inequality $H\geq C+1$ translates exactly into
the displayed exceptional family with odd $m$.

\paragraph{One odd entry.}
Let $j$ be its index. In the outcome test, the parity condition
for $P$ outside the region $H<C$ holds precisely when $j=n$.
Also $C$ is odd precisely when $j\notin\{\iota,n\}$.
The value formula therefore simplifies to
\begin{equation}
 R(x)=\min(H,C)-\mathbf1_{\{j=\iota,\ H\geq C\}}.
 \label{eq:gm-one-odd}
\end{equation}
The indicator in \eqref{eq:gm-one-odd} equals one when both stated
conditions hold and zero otherwise. Let $\ell$ be the first index
in the block of largest even
entries. The GM-move selects $j,\ell$, and the successor's
unique odd entry has index $\ell$. Thus
\[
 R(y)=\min(H-1,C-\delta)
       -\mathbf1_{\{\ell=\iota,\ H-1\geq C-\delta\}}.
\]

We record the ordering facts that resolve the possible ties.
If $j<n$, the largest even block follows the odd pile, so
$\ell>j$; if also $\ell<n$, the final two piles are equal.
If $x_{n-1}=x_n$ and the total is odd, then $H<C$:
for four and five piles, respectively,
\[
 C-H=\frac{x_2-x_1+1}{2}\geq1,
 \qquad
 C-H=\frac{x_1-x_2+x_3+1}{2}\geq1.
\]
When $\delta=2$, both selected indices contribute to $C$,
so $j<n$ and $\ell<n$. The largest even value consequently
occurs at both final indices, and the displayed inequalities
give $R(y)=H-1=R(x)-1$.

When $\delta=1$, the minima in the last two value formulas
differ by one. The source correction can occur only if $j=\iota$;
then $\ell<n$, so the largest piles tie and $H<C$, excluding
that correction. The successor correction can occur only if
$\ell=\iota$. Since here $j\ne n$, the odd pile precedes the
largest even block, and again the largest piles tie and $H<C$.
Thus neither correction is present, and $R(y)=R(x)-1$.

Finally, $\delta=0$ means $\{j,\ell\}=\{\iota,n\}$.
If $j=n$, then
\[
 R(y)=\min(H-1,C)-\mathbf1_{\{H-1\geq C\}}
     =\min(H,C)-1=R(x)-1.
\]
If $j=\iota$, then $R(y)=\min(H-1,C)$. Comparing this with
\eqref{eq:gm-one-odd} gives the usual decrease for $H<C$,
equality $R(y)=R(x)=C-1$ for $H=C$, and
$R(y)=R(x)+1=C$ for $H>C$. The exceptional condition
$j=\iota$, $H\geq C$ is exactly the displayed family with even
$m$. Together with the two-odd case, this proves completeness.

\paragraph{The values and an optimal alternative.}
In either exceptional family, $C=C_n$ is even and
\[
 H=C_n+\left\lfloor\frac{m-M_n+1}{2}\right\rfloor.
\]
Moreover, $M_4-2c=2(b-a)\geq2$ and
$M_5-2d=2(a+c-b)\geq2$. Thus the last pile is strictly
largest, and the GM-move selects indices $\iota,n$ in both
families, including every possible tie among the other piles.
The preceding cases give precisely the asserted source and GM
successor values. The proposed alternative decreases two
positive even entries and yields, respectively,
\[
 (2a+1,2b-1,2c-1,m),\qquad
 (2a,2b+1,2c-1,2d-1,m).
\]
These vectors remain sorted because $b\geq a+1$ in the first
case and $c\geq b+1$ in the second. Their strategic thresholds are
$C_n-2$, their token bounds are $H-1\geq C_n-1$, and
their parity patterns satisfy the $P$-condition. The main
formula gives remoteness $C_n-2$ in both cases, proving
optimality.
\end{proof}

At $m=M_n$, the GM-successor is still $N$, so the GM-move
loses a winning position. At $m>M_n$, its successor is $P$:
the move preserves a forced win, but finishing optimally from
that successor takes $1+C_n$ moves in total instead of
$C_n-1$. It therefore delays the fastest forced win by two
moves and is not optimal for Smith remoteness. This distinction
makes precise the winning-play interpretation of the
above-threshold exceptions discussed in \cite{GMN}.

Theorem~\ref{thm:main-remoteness} also applies to positions outside
this parity domain, where an optimal move can always be obtained by
the finite comparison of successor values described in
Section~\ref{subsec:optimal-move}.

\section{The GM-rule for six piles}
\label{sec:gm-six}




Proposition~\ref{prop:gm-comparison} proves the completeness of the
four- and five-pile exception families proposed in \cite{GMN}, on the
parity domain considered there. We now apply the same comparison to the
six-pile formula in Theorem~\ref{thm:main-remoteness}. The resulting
classification covers every nonterminal position, including positions
with fewer than four even piles, once the choice permitted by the general
GM-rule on that remaining domain has been specified. The outcome
classification of \cite{CGKPV} enters through
Corollary~\ref{cor:compact-outcome}, so the result is a consequence of
the remoteness theorem and its established outcome test.

\subsection{The rule, its domain, and the comparison of values}

Throughout this section a position is written as
\[
 x=(a,b,c,d,e,f),\qquad 0\leq a\leq b\leq c\leq d\leq e\leq f.
\]
If at least four entries are even, GM retains the four smallest even
entries and decreases the other two. If fewer than four entries are
even, it retains all even entries and completes the four retained
entries with the largest odd entries.
At a tie, the retained entries are chosen from the rightmost indices. 

We denote its successor by $g(x)$. The selected entries form an initial
segment of each block of equal entries, so $g(x)$ is already sorted.
Moreover, a nonterminal position has at most four zero entries, and all
of them are retained. Thus the two entries decreased by the rule are
positive, including when some of the other piles are empty. We call
the position a \emph{GM-exception} when
\begin{equation}
 R(g(x))\ne R(x)-1.
 \label{eq:gm6-exception}
\end{equation}
By \eqref{eq:optimal-move}, this definition applies both to the player
who can force a win and to the player who can only delay defeat.

The domain with at least four even entries is invariant under GM. In
fact, if $m$ is the number of even entries before a move, their number
after the move is
\begin{equation}
 m'=\begin{cases}10-m,&m\geq4,\\m+2,&m<4.\end{cases}
 \label{eq:gm6-even-count}
\end{equation}
For $m\geq4$, the four retained even entries remain even and every odd
entry is decreased and becomes even. For $m<4$, the rule decreases two
odd entries. Thus a position outside the invariant domain enters it
after at most two GM-moves. This observation explains why the original
comparison first considers that domain, but it does not assert that
the preceding moves are Smith-optimal; these moves are included in
the classification below.

We retain the quantities $S,H,\epsilon,r,C$ and the condition $E$
from Sections~\ref{sec:formula} and~\ref{sec:outcomes}, and write
\begin{equation}
 L=b+d+e,\qquad U=a+b+2d-\epsilon,
 \qquad C=\max(L,U)=L+\max(0,r-\epsilon).
 \label{eq:gm6-branches}
\end{equation}
Let $o$ denote the number of odd entries among \emph{all six}
coordinates. As in the preceding section, $\ev(t)$ and $\od(t)$
denote the greatest even and greatest odd integers not exceeding $t$.
We shall also use the even integer
\begin{equation}
 J=2\left\lceil\frac C2\right\rceil=\od(C)+1.
 \label{eq:gm6-J}
\end{equation}

For a legal move that leaves the vector sorted, let
$\delta_a,\ldots,\delta_f\in\{0,1\}$ indicate the two selected
coordinates. Primes refer to the successor. Direct substitution gives
\begin{align}
 H'&=H-1,& L'&=L-\delta_b-\delta_d-\delta_e,\nonumber\\
 \epsilon'&=(\epsilon+\delta_c-\delta_d)\bmod2,&
 U'&=U-\delta_a-\delta_b-2\delta_d+\epsilon-\epsilon'.
 \label{eq:gm6-transition}
\end{align}
These identities and the parity conditions in $E$ reduce the comparison
of the two remoteness values to elementary equalities and inequalities.
The arguments below include the boundary equalities, because the nature
of an exception can change at such a boundary.

\subsection{The seven families with at least four even entries}

\begin{theorem}[Six-pile exceptions in the invariant domain]
\label{thm:gm6-seven}
Among nonterminal sorted six-pile positions with at least four even
entries, the GM-exceptions are exactly the following seven families.

Families I--VI are specified in Table~\ref{tab:gm6-six-families}.
In each row, the listed coordinates are precisely the odd coordinates;
all the other coordinates are even. In addition to the condition in
that row, impose
\begin{equation}
 H\geq J+o-1.
 \label{eq:gm6-six-threshold}
\end{equation}
Thus the threshold is $H\geq J$ when $o=1$ and $H\geq J+1$
when $o=2$. In every such exception,
\begin{equation}
 R(x)=J-1,\qquad
 R(g(x))=\begin{cases}
 J-1,&o=1\text{ and }H=J,\\
 J,&\text{otherwise}.
 \end{cases}
 \label{eq:gm6-six-values}
\end{equation}
The replacement pair in the last column of the table gives a legal
successor of remoteness $J-2$ and is therefore Smith-optimal.

Family VII consists of the positions satisfying
\begin{equation}
 a,b,c,d,e\text{ even},\qquad a>0,\qquad c<d=e,
 \qquad f\geq f_*-1,
 \quad f_*=J-c,
 \label{eq:gm6-seventh}
\end{equation}
where the hypotheses give $J=C=a+b+2d$. The GM-move decreases
$d,f$, and
\begin{equation}
 R(x)=\begin{cases}J-1,&f=f_*-1,\\J,&f\geq f_*,\end{cases}
 \qquad R(g(x))=J-3.
 \label{eq:gm6-seventh-values}
\end{equation}
Decreasing $a,f$ instead is Smith-optimal. Its successor has
remoteness $J-2$ at $f=f_*-1$ and $J-1$ at $f\geq f_*$.
Every other nonterminal position in this domain satisfies
$R(g(x))=R(x)-1$.
\end{theorem}

\Needspace{13\baselineskip}
\begin{center}
\captionsetup{hypcap=false}
\captionof{table}{The six exceptional families with a winning source.
The size condition \eqref{eq:gm6-six-threshold} is required in every row.}
\label{tab:gm6-six-families}
\begin{tabularx}{\linewidth}{@{}cXll@{}}
\toprule
Family&Odd coordinates&Additional condition&Optimal pair\\
\midrule
I&$a$, or $a,f$&$r<0$&$b,e$\\
II&$c$, or $c,f$&None&$d,e$\\
III&$e$, or $e,f$&$r>0$&$a,b$\\
IV&$a,c$&None&$b,d$\\
V&$b,c$&$r>0$&$a,d$\\
VI&$c,e$&$r>0$&$d,f$\\
\bottomrule
\end{tabularx}
\end{center}

The first six families have the same interpretation as the exceptions
in Proposition~\ref{prop:gm-comparison}: at the one-odd boundary the
GM-successor is still $N$, while in the other cases GM preserves the
forced win but delays its fastest completion by two moves. Family VII
also includes losing sources. Above its boundary, GM gives up two
moves of possible resistance, although it cannot change the losing
outcome. We prove completeness by separating the possible values
$o=2,1,0$, and then verify the replacement moves.

\begin{proof}
\par\smallskip\noindent\textbf{Two odd entries.}\quad
GM decreases both odd entries, so the successor is all even and is
$P$, whereas the source is $N$. Applying
\eqref{eq:gm6-transition} to the fifteen possible odd pairs gives
\[
 C'=\od(C)-1+\Delta,\qquad \Delta\in\{0,2\}.
\]
The pairs for which $\Delta$ can be nonzero are exactly
\[
\begin{array}{c|cccccc}
\text{Odd pair}&ac&af&bc&ce&cf&ef\\\hline
\Delta=2\text{ exactly when}&\text{always}&r<0&r>0&r>0&\text{always}&r>0.
\end{array}
\]
For the other nine pairs, and when a displayed condition fails,
$\Delta=0$. Put $Q=\od(C)-1=J-2$, which is even. The main
formula and its outcome test give
\[
 R(x)-1=\min\bigl(\ev(H-1),Q\bigr),\qquad
 R(g(x))=\min\bigl(\ev(H-1),Q+\Delta\bigr).
\]
The two values agree when $\Delta=0$. When $\Delta=2$, they
are unequal exactly when $\ev(H-1)>Q$, or equivalently
$H\geq Q+3=J+1$. At and above this threshold the source and
GM-successor values are $J-1$ and $J$, respectively. The six
displayed pairs are precisely the two-odd cases of
Table~\ref{tab:gm6-six-families}.

\par\smallskip\noindent\textbf{One odd entry before the last coordinate.}\quad
Let $j\in\{1,\ldots,6\}$ be the index of the unique odd entry.
Then $E$ holds exactly when $j=6$, and the value formula becomes
\begin{equation}
 R(x)=\min(H,C)-
 \mathbf1_{\{j\ne6,\ C\text{ even},\ H\geq C\}}.
 \label{eq:gm6-one-odd}
\end{equation}
The indicator equals one when all three displayed conditions hold,
and equals zero otherwise. Let $\ell$ be the first index in the
block of largest even entries. GM selects indices $j,\ell$, and
the successor's unique odd entry has index $\ell$.

Suppose first that $j<6$ and the largest even entries tie. Then
$j<\ell\leq5$ and $e=f$. Since the total is odd,
\[
 L-H=\frac{(b-a)+(d-c)+1}{2}\geq1,
\]
so $R(x)=H$. If $\ell\leq4$, the successor still has equal final
entries, and the same inequality gives $R(g(x))=H-1$. If
$\ell=5$ and $j\in\{1,3\}$, the quantity $L$ decreases by
one, so $L'>H'$ and the conclusion is unchanged. If $\ell=5$
and $j\in\{2,4\}$, then $L$ decreases by two and $L'\geq H'$.
Only equality needs further attention: here $L$ is odd and
$H'=L-2$ is odd. If $C'>H'$, the value is $H'$; if $C'=H'$,
its oddness makes the indicator in \eqref{eq:gm6-one-odd} vanish,
again giving $H'$. Thus none of these tied-largest cases is
exceptional. Also $H<L\leq C\leq J$, so none satisfies the
size condition in the theorem.

Now suppose that $j<6$ and $f$ is strictly largest. The GM pair is
$x_j,f$, and the unique odd entry of the successor is last.
Consequently $R(g(x))=\min(H-1,C')$. The complete calculation of
$C'$ is as follows.
\Needspace{14\baselineskip}
\begin{center}
\begin{tabular}{@{}llll@{}}
\toprule
Odd coordinate&Condition&Parity of $C$&$C'$\\
\midrule
$a$&$r<0$&Even&$C$\\
$a$&$r>0$&Odd&$C-1$\\
$b$&All&Odd&$C-1$\\
$c$&$r\leq0$&Even&$C$\\
$c$&$r\geq2$&Odd&$C+1$\\
$d$&All&Odd&$C-1$\\
$e$&$r<0$&Odd&$C-1$\\
$e$&$r>0$&Even&$C$\\
\bottomrule
\end{tabular}
\end{center}
The parity of $r$ is odd in the $a,e$ rows and even in the $c$
rows, so the conditions include every possible integer value.
When $C'=C-1$ and $C$ is odd, \eqref{eq:gm6-one-odd} gives the
required decrease by one. When $C'=C$ and $C$ is even, an
exception occurs exactly for $H\geq C$: at equality both values
are $C-1$, and above equality the successor value is $C$. When
$C'=C+1$ and $C$ is odd, the corresponding threshold is
$H\geq C+1$. In each exceptional row $J$ is the even value
$C$ or $C+1$, so these are exactly Families I--III with $o=1$,
including the boundary values in \eqref{eq:gm6-six-values}.

\par\smallskip\noindent\textbf{The last coordinate is the unique odd entry.}\quad
The first five coordinates are now even, $C$ is even, and
$R(x)=\min(H,C)$. Let $\ell$ again be the first index of their
largest even block. If $\ell=1$ or $2$, substitution gives
$C'=C-1$, an odd integer, and GM is optimal. If $\ell=3$, write
$c=d=e=v$. For $a>0$ the same conclusion holds. For $a=0$,
one instead has $C'=C$ even, and the successor's odd entry is
$c$, so \eqref{eq:gm6-one-odd} gives
\begin{equation}
 R(g(x))=\min(H-1,C)-\mathbf1_{\{H-1\geq C\}}
       =\min(H,C)-1.
 \label{eq:gm6-indicator-identity}
\end{equation}
If $\ell=5$, then $r<0$ gives $C'=C-1$ odd, while $r\geq0$
gives $C'=C$ even; in the latter case the successor's odd entry
is $e$ and \eqref{eq:gm6-indicator-identity} again proves
optimality.

The remaining possibility is $\ell=4$, so $c<d=e$. When $a=0$,
one again has $C'=C-1$ odd. When $a>0$, however,
$C'=C-3$ is odd, and
\[
 R(x)=\min(H,C),\qquad R(g(x))=\min(H-1,C-3).
\]
These fail to differ by one exactly when $H\geq C-1$. Here
$C=J=a+b+2d$, the first five coordinates sum to $J+c$, and
$f$ is odd, so the condition is precisely $f\geq J-c-1=f_*-1$.
At the boundary $f=f_*-1$ one has $H=J-1$, and at every larger
admissible odd $f$ one has $H\geq J$. This proves the odd-$f$
part of Family VII with the stated values.

\par\smallskip\noindent\textbf{No odd entries.}\quad
The source is $P$, the GM-successor has two odd entries and is $N$,
and $C$ is even. Thus
\[
 R(x)=\ev(\min(H,C)),\qquad
 R(g(x))=\od(\min(H-1,C')).
\]
Write $C'=C-t$. The calculations below give $0\leq t\leq3$.
For $t=0,1$, the move is optimal; for $t=2,3$, it is exceptional
exactly when $H\geq C$. If the maximum $f$ is unique, the
possible pairs are $af,bf,cf,df,ef$. If the maximum is repeated,
the pair is one of $ab,bc,cd,de,ef$, because the two selected
entries are the first two in the largest block. The pairs
$af,bf,cf,ef$ always have $t\leq1$. The other cases are
recorded in Table~\ref{tab:gm6-even-ties}.

\Needspace{12\baselineskip}
\begin{center}
\captionsetup{hypcap=false}
\captionof{table}{The remaining all-even GM-moves, including tied maxima.}
\label{tab:gm6-even-ties}
\small
\begin{tabular}{@{}llll@{}}
\toprule
Pair&Required equalities&$t=C-C'$&$C-H$\\
\midrule
$ab$&$a=b=c=d=e=f=v>0$&$2$&$v$\\
$bc$&$a<b=c=d=e=f=v$&$1$ if $a=0$, else $2$&$(a+v)/2$\\
$cd$&$b<c=d=e=f=v$&$1$ if $a=0$, else $2$&$(a+b)/2$\\
$de$&$c<d=e=f=v$&$2$ if $a=0$, else $3$&$(a+b+v-c)/2$\\
$df$&$c<d=e<f$&$1$ if $a=0$, else $3$&$(a+b+2d-c-f)/2$\\
\bottomrule
\end{tabular}
\end{center}
In each of the first four rows, $t\geq2$ implies $C-H>0$,
which prevents an exception. In the last row the exception condition
is $a>0$ and $f\geq a+b+2d-c=f_*$. This is the even-$f$ part
of Family VII. Together with the preceding odd-count cases, it
proves that there are no other exceptions in the invariant domain.

\par\smallskip\noindent\textbf{The replacement moves.}\quad
All listed replacements are legal and leave the vector sorted.
In Family I, parity gives $b>a$, and $r<0$ gives $e>d$.
In Family II, $d>c$, and if $d=e$ both entries of that initial
part of the tied block are selected. In Family III, $r>0$ forces
$a>0$, and selecting $a,b$ respects any ties. In Family IV,
one has $b>a$ and $d>c$. In Family V, one has $a>0$ and $d>c$.
Finally, in Family VI, $d>c$ and $f>e$ follow from the parities.
The respective formulas for the strategic threshold after a replacement move are
\[
\begin{array}{c|l}
\text{Family}&C_{\rm alt}\\\hline
\mathrm{I},\mathrm{II}&\max(L-2,U-1)\\
\mathrm{III},\mathrm{V}&\max(L-1,U-2)\\
\mathrm{IV}&C-2\\
\mathrm{VI}&\max(L-1,U-1).
\end{array}
\]
Using the parity and sign conditions of each family, every displayed
expression is $J-2$. The successor satisfies $E$, and its token
bound is $H-1\geq J-1$. The outcome criterion therefore makes it
$P$, and the main formula gives its remoteness as $J-2$.

For Family VII, the inequality
\[
 f_*-1-e=a+b+d-c-1\geq5
\]
follows from $a\geq2$, $b\geq2$, and $d-c\geq2$. Thus $f>e$,
including at the threshold, and the replacement $af$ is legal and
sorted. Its strategic threshold is $J-1$, an odd integer. At $f=f_*-1$,
its token bound is $J-2$, and the odd-total alternative of
\eqref{eq:compact-outcome} makes it $P$ with value $J-2$.
For $f\geq f_*$ its token bound is at least $J-1$, its outcome
is $N$, and its remoteness is $J-1$. This proves every replacement
assertion and completes the theorem.
\end{proof}

\subsection{Positions with fewer than four even entries}

We now consider $o\geq3$. With the completion fixed above, GM
decreases the two smallest odd entries, which are positive and form
initial segments within any equal-value blocks. A parity word
$p_1\cdots p_6$ records all six coordinates, with $p_i=0$ for an
even entry and $p_i=1$ for an odd entry. An indicator
$\mathbf1_{\{Q\}}$ is one when $Q$ holds and zero otherwise.

\begin{theorem}[Six-pile exceptions on the remaining parity classes]
\label{thm:gm6-remaining}
For a position with exactly three odd entries, the GM-move is
exceptional precisely under the conditions in
Table~\ref{tab:gm6-three-odd}.

With exactly four odd entries, the three parity words
\[
 \mathtt{001111},\qquad\mathtt{110011},\qquad\mathtt{111100}
\]
are exceptional exactly when
\begin{equation}
 r\geq2\quad\text{and}\quad H\geq C.
 \label{eq:gm6-four-odd}
\end{equation}
In each such exception, $R(x)=C$ and $R(g(x))=C-3$.
Every other four-odd parity word is exceptional, with no additional
condition on the pile sizes.

For five odd entries, the complete conditions are given in
Table~\ref{tab:gm6-five-odd}. When all six entries are odd,
GM is always Smith-optimal.
\end{theorem}

\Needspace{18\baselineskip}
\begin{center}
\captionsetup{hypcap=false}
\captionof{table}{Necessary and sufficient GM-exception conditions with three odd entries.}
\label{tab:gm6-three-odd}
\begin{tabularx}{\linewidth}{@{}Xl@{}}
\toprule
Parity word&Exactly when exceptional\\
\midrule
$\mathtt{001011}$&$r\geq1$ and $H\geq C+1$\\
$\mathtt{001110}$, $\mathtt{110010}$&$r\geq2$ and $H\geq C-1$\\
$\mathtt{010110}$&$H\geq C-\mathbf1_{\{r\geq2\}}$\\
$\mathtt{011001}$&$r\geq2$ and $H\geq C$\\
$\mathtt{011010}$, $\mathtt{011100}$, $\mathtt{101001}$,
$\mathtt{110100}$, $\mathtt{111000}$&$H\geq C$\\
$\mathtt{100110}$&$H\geq C-\mathbf1_{\{r\geq3\}}$\\
$\mathtt{101010}$, $\mathtt{101100}$&$H\geq C+\mathbf1_{\{r\leq0\}}$\\
$\mathtt{000111}$, $\mathtt{001101}$, $\mathtt{010011}$,
$\mathtt{010101}$, $\mathtt{100011}$, $\mathtt{100101}$,
$\mathtt{110001}$&Never\\
\bottomrule
\end{tabularx}
\end{center}

\Needspace{9\baselineskip}
\begin{center}
\captionsetup{hypcap=false}
\captionof{table}{Necessary and sufficient GM-exception conditions with five odd entries.}
\label{tab:gm6-five-odd}
\begin{tabularx}{\linewidth}{@{}Xl@{}}
\toprule
Parity word&Exactly when exceptional\\
\midrule
$\mathtt{011111}$, $\mathtt{101111}$,
$\mathtt{110111}$, $\mathtt{111011}$&$H\geq C$\\
$\mathtt{111101}$&$r\geq2$ and $H\geq C-1$\\
$\mathtt{111110}$&Never\\
\bottomrule
\end{tabularx}
\end{center}

Theorems~\ref{thm:gm6-seven} and~\ref{thm:gm6-remaining} together
classify every nonterminal six-pile position. In particular, the
exceptional set outside the invariant domain includes twelve entire
four-odd parity classes. Consequently, the small exceptional families
in the earlier comparison should not be interpreted as a statement
that GM is nearly always optimal throughout the six-pile game.

\begin{proof}
\par\smallskip\noindent\textbf{Reduction for odd totals.}\quad
When $S$ is odd, define
\[
 V=\begin{cases}\ev(C),&E,\\\od(C),&\neg E.\end{cases}
\]
The main formula and Corollary~\ref{cor:compact-outcome} imply
\begin{equation}
 R(x)=\min(H,V).
 \label{eq:gm6-odd-scalar}
\end{equation}
Indeed, for $H<C$ the outcome is determined by the parity of $H$,
so the value is $H$; also $V\geq C-1\geq H$ in that case.
For $H\geq C$, the outcome is determined by $E$ and the value is
$V$. The same identity holds at the successor, with its own
rounded threshold $V'$, and hence
\begin{equation}
 R(g(x))=\min(H-1,V'),\qquad
 R(x)-1=\min(H-1,V-1).
 \label{eq:gm6-scalar-comparison}
\end{equation}
The comparison of these two minima gives the exhaustive alternatives
\begin{equation}
\begin{array}{ll}
V'=V-1:&\text{GM is always optimal},\\
V'\geq V:&\text{GM is exceptional exactly when }H\geq V+1,\\
V'\leq V-2:&\text{GM is exceptional exactly when }H\geq V'+2.
\end{array}
\label{eq:gm6-scalar-test}
\end{equation}
For example, when $V'\geq V$, the two minima agree for
$H-1\leq V-1$ and are unequal for $H-1\geq V$.
When $V'\leq V-2$, they agree for $H-1\leq V'$ and are unequal
for $H-1\geq V'+1$. This verifies the weak inequalities at the
boundaries, which are needed in several rows of the classification.

\par\smallskip\noindent\textbf{All three-odd and five-odd transitions.}\quad
Let $\delta_i$ mark the first two odd indices, and set
\[
 \ell=\delta_b+\delta_d+\delta_e,\qquad
 w=\delta_a+\delta_b+2\delta_d-\epsilon+\epsilon'.
\]
Equation~\eqref{eq:gm6-transition} gives
\begin{equation}
 C'=L+\max(-\ell,r-\epsilon-w).
 \label{eq:gm6-remaining-C}
\end{equation}
Rounding a maximum to a fixed parity is the same as taking the
maximum of its rounded arguments. Thus the source parity word and
the word obtained by changing its first two ones to zeros determine
$V$ and $V'$ directly. Table~\ref{tab:gm6-rounded-thresholds}
records all twenty three-odd words and all six five-odd words.
The selected pair is written in one-based coordinate indices.

\begingroup\small
\begin{longtable}{@{}lcccl@{}}
\caption{Complete rounded-threshold calculations for the remaining odd-total cases.}
\label{tab:gm6-rounded-thresholds}\\
\toprule
Parity word&GM pair&$r\bmod2$&$V-L$&$V'-L$\\
\midrule
\endfirsthead
\multicolumn{5}{l}{\small Table~\thetable\ continued}\\
\toprule
Parity word&GM pair&$r\bmod2$&$V-L$&$V'-L$\\
\midrule
\endhead
\bottomrule\endfoot
$\mathtt{000111}$&45&0&$\max(-1,r-1)$&$\max(-2,r-2)$\\
$\mathtt{001011}$&35&1&$\max(0,r-1)$&$\max(-1,r)$\\
$\mathtt{001101}$&34&1&$\max(0,r-1)$&$\max(-1,r-2)$\\
$\mathtt{001110}$&34&0&$\max(0,r)$&$\max(-1,r-3)$\\
$\mathtt{010011}$&25&1&$\max(-1,r)$&$\max(-2,r-1)$\\
$\mathtt{010101}$&24&1&$\max(-1,r-2)$&$\max(-2,r-3)$\\
$\mathtt{010110}$&24&0&$\max(0,r-2)$&$\max(-2,r-4)$\\
$\mathtt{011001}$&23&0&$\max(0,r-2)$&$\max(-1,r-1)$\\
$\mathtt{011010}$&23&1&$\max(-1,r-2)$&$\max(-1,r-2)$\\
$\mathtt{011100}$&23&1&$\max(-1,r)$&$\max(-1,r-2)$\\
$\mathtt{100011}$&15&0&$\max(0,r)$&$\max(-1,r-1)$\\
$\mathtt{100101}$&14&0&$\max(0,r-2)$&$\max(-1,r-3)$\\
$\mathtt{100110}$&14&1&$\max(-1,r-2)$&$\max(-1,r-4)$\\
$\mathtt{101001}$&13&1&$\max(-1,r-2)$&$\max(0,r-1)$\\
$\mathtt{101010}$&13&0&$\max(0,r-2)$&$\max(0,r-2)$\\
$\mathtt{101100}$&13&0&$\max(0,r)$&$\max(0,r-2)$\\
$\mathtt{110001}$&12&1&$\max(0,r-1)$&$\max(-1,r-2)$\\
$\mathtt{110010}$&12&0&$\max(0,r)$&$\max(-1,r-3)$\\
$\mathtt{110100}$&12&0&$\max(-1,r-1)$&$\max(-1,r-3)$\\
$\mathtt{111000}$&12&1&$\max(0,r-1)$&$\max(-2,r-3)$\\
\midrule
$\mathtt{011111}$&23&0&$\max(0,r)$&$\max(-2,r-2)$\\
$\mathtt{101111}$&13&1&$\max(-1,r)$&$\max(-1,r-2)$\\
$\mathtt{110111}$&12&1&$\max(0,r-1)$&$\max(-2,r-3)$\\
$\mathtt{111011}$&12&0&$\max(-1,r-1)$&$\max(-1,r-3)$\\
$\mathtt{111101}$&12&0&$\max(0,r)$&$\max(-1,r-3)$\\
$\mathtt{111110}$&12&1&$\max(0,r-1)$&$\max(-1,r-2)$\\
\end{longtable}
\endgroup

Combining this table with \eqref{eq:gm6-scalar-test} proves the
three-odd and five-odd assertions. To spell out one of the changes
of threshold, consider $\mathtt{100110}$. Here $r$ is odd and
$C-V=1$. If $r\leq1$, the two rounded thresholds are equal,
so an exception occurs exactly for $H\geq V+1=C$. If $r\geq3$,
one has $V'=V-2$, so the condition is $H\geq V'+2=C-1$.
These are precisely the two alternatives expressed by
$H\geq C-\mathbf1_{\{r\geq3\}}$ in the classification table.

The equality cases in the words $\mathtt{001110}$,
$\mathtt{110010}$, and $\mathtt{111101}$ deserve separate
mention. On their branch $r\geq2$, one has $V=C$ even and
$V'=C-3$. At $H=C-1$ the source and successor are both $N$,
with values $C-1$ and $C-3$. For $H\geq C$, the source is $P$
with value $C$ and the successor has value $C-3$. The single
threshold $H\geq C-1$ therefore includes both the loss of a
forced win and a reduction in the losing player's resistance.
All the other rows follow by the same comparison, and the
displayed parity of $r$ excludes any missing intermediate case.

\par\smallskip\noindent\textbf{Four odd entries.}\quad
The total is even, so the outcome is determined by $E$. Solving its
three congruences with even total parity gives exactly
\[
 \mathtt{000000},\quad\mathtt{001111},\quad
 \mathtt{110011},\quad\mathtt{111100}.
\]
The GM-successor of every four-odd position has two odd entries,
and therefore is $N$. If the source does not satisfy $E$, it too
is $N$, so the two remotenesses are odd and cannot differ by one.
This proves the unconditional exception statement for the other
twelve four-odd words.

For the three four-odd words satisfying $E$, one has $\epsilon=0$,
$r$ even, and $L,C$ even. GM selects $cd$ for
$\mathtt{001111}$ and $ab$ for the other two words. In all three
cases,
\[
 C'=\max(L-1,U-2)
 =\begin{cases}C-1,&r\leq0,\\C-2,&r\geq2.\end{cases}
\]
For $r\leq0$, parity rounding in the main formula gives
$R(g(x))=R(x)-1$. For $r\geq2$, that formula gives
\[
 R(x)=\min\bigl(\ev(H),C\bigr),\qquad
 R(g(x))=\min\bigl(\ev(H)-1,C-3\bigr).
\]
The difference fails to be one exactly when $\ev(H)\geq C$,
which is equivalent to $H\geq C$ since $C$ is even. At an
exception the values are $C$ and $C-3$. At the excluded boundary
$H=C-1$, they are $C-2$ and $C-3$, so GM is optimal there.

\par\smallskip\noindent\textbf{Six odd entries.}\quad
GM decreases $a,b$, producing the $E$-word $\mathtt{001111}$.
The source is $N$ and the successor is $P$. Since $L$ is odd
and $U$ is even,
\[
 C'=\max(L-1,U-2)=\od(C)-1.
\]
Using $\ev(H-1)=\od(H)-1$ in the main formula yields
\[
 R(g(x))=\min\bigl(\ev(H-1),C'\bigr)
 =\min\bigl(\od(H),\od(C)\bigr)-1=R(x)-1.
\]
This proves optimality for the all-odd word. Every transition used
above is legal and sorted under the specified rule, so equal entries,
zeros, and odd entries of size one introduce no omitted cases.
\end{proof}

\subsection{Recovery of the earlier families and optimal play}

The connection with Proposition~\ref{prop:gm-comparison} can be made
exact by adding zero piles. If $a=0$, Families I and IV are impossible
because they require $a$ to be odd; Families III, V, and VI are
impossible because they require $r=a+d-e>0$; and Family VII requires
$a>0$. Only Family II remains. In that family $r=d-e\leq0$,
so $J=L=b+d+e$. A single leading zero gives the five-pile
coordinates $(b,c,d,e,f)=(x_1,x_2,x_3,x_4,x_5)$, for which the
two odd-count alternatives combine to the threshold
\[
 x_5\geq x_1+x_3+x_4-x_2+1.
\]
With $(x_1,x_2,x_3,x_4)=(2\alpha,2\beta+1,2\gamma,2\delta)$,
this is $x_5\geq2(\alpha+\gamma+\delta-\beta)$, exactly the
five-pile family in that proposition. The replacement $de$ becomes
the original pair $3,4$.

Adding two leading zeros instead gives the four-pile threshold
\[
 x_4\geq x_2+x_3-x_1+1,
\]
which becomes $x_4\geq2(\beta+\gamma-\alpha)$ for
$(x_1,x_2,x_3)=(2\alpha+1,2\beta,2\gamma)$; the replacement
$de$ becomes the original pair $2,3$. On the parity domains of
Proposition~\ref{prop:gm-comparison}, the added zero piles are
retained by GM, so this reduction preserves the prescribed move as
well as the game. Thus the six-pile theorem extends the earlier
exception families exactly, while the other six families in
Theorem~\ref{thm:gm6-seven} cannot occur after these zero-padding
reductions.

For a concrete instance of the additional losing-position phenomenon,
consider $x=(2,2,2,4,4,10)$. Here $H=C=12$ and $x$ is $P$.
The tie convention makes GM decrease the first size-four pile and
the largest pile, giving
\[
 (2,2,2,4,4,10)\to(2,2,2,3,4,9),
 \qquad R(x)=12,\quad R(g(x))=9.
\]
Decreasing $a,f$ instead gives $(1,2,2,4,4,9)$, with remoteness
$11$. This is Family VII: the losing player can force two more
moves of resistance than the GM choice allows. If the last pile is
$9$ instead of $10$, the source value is $11$, the GM-successor
value is $9$, and the replacement value is $10$, illustrating the
winning-position boundary of the same family.

\begin{corollary}[A Smith-optimal rule for every six-pile position]
\label{cor:gm6-optimal-rule}
At a nonterminal position outside the exception lists, use GM.
For an exception in Theorem~\ref{thm:gm6-seven}, use the replacement
specified there. For an exception in
Theorem~\ref{thm:gm6-remaining}, evaluate
\eqref{eq:main-formula} on the at most fifteen legal successors
and choose one whose remoteness is $R(x)-1$.
This procedure gives a Smith-optimal move at every nonterminal
six-pile position.
\end{corollary}

\begin{proof}
The two classification theorems prove the first two assertions.
For the third, the defining recurrence
\eqref{eq:smith-definition} guarantees a successor of remoteness
$R(x)-1$, as explained in Section~\ref{subsec:optimal-move}.
The explicit value formula identifies such a successor among the
finitely many legal coordinate pairs.
\end{proof}

For $n\geq7$ piles with $k=2$, a complete characterization of the
$P$-positions itself remains open, and empirical computations indicate
that additional piecewise-linear branches and parity adjustments enter
both the outcome classification and the remoteness function. Determining
whether a unified threshold-and-rounding formula extends beyond six
piles is a natural direction for future work.

\section{How the proof establishes optimal duration}
\label{sec:proof-guide}

The proof in Section~\ref{sec:r6-human-proof} verifies the six-pile
formula, from which the smaller cases follow by the zero-padding
argument in Section~\ref{sec:formula}. Its main task is to compare the
candidate value at a position with the values at its legal successors:
the comparison must bound every option relevant to the Smith recurrence
and must be attained by at least one legal move. The two ingredients of
the formula have different roles in this comparison, since $H$ decreases
by exactly one on every move, whereas the change in $C$ depends on the
selected coordinates and their parities.

Section~\ref{subsec:r6-move-algebra} develops the move calculations using
the gaps between consecutive coordinates. The sorting convention is
justified before the tables are used, so that the same calculations
apply when piles are equal or empty. The parity table then records all
fifteen coordinate pairs, giving bounds for moves into $E$ and choices
that attain equality. The accompanying legality checks explain why the
selected move remains available when a gap is zero. These facts settle
the even-total case, where the outcome classification depends only on
$E$, and provide the first part of the odd-total argument.

For odd total, the proof distinguishes the region where $C$ determines
the candidate from the region where $H$ does so. A move can cross between
these regions, and the crossing lemma calculates the value of every
such successor that is a $P$-position. The exceptional boundary produces
the one-unit difference illustrated in
Section~\ref{subsec:example-crossing}. In the cases where every
$P$-successor has the required value, the outcome classification supplies
the existence of an attaining move; the remaining cases are completed
by explicit legal choices that stay in the appropriate region.

The terminal positions provide the initial values for induction on
the total number of tokens. Since every successor has total $S-2$,
the established bounds and attaining moves identify the minimum or
maximum in the Smith recurrence and hence determine the remoteness
at the current position. This completes the proof for arbitrary pile
sizes once the finite list of move types and boundary cases has been
treated.

\section{A proof of the six-pile remoteness formula}
\label{sec:r6-human-proof}

We prove the six-pile case of Theorem~\ref{thm:main-remoteness}; the
zero-padding argument in Section~\ref{sec:formula} then supplies the
smaller cases.  The only external game-theoretic input is the outcome
classification from 
\cite{CGKPV}, stated in Proposition~\ref{prop:published-outcome}.
The proof follows the recurrence argument outlined in
Section~\ref{sec:proof-guide}, with the legality checks and boundary
cases given explicitly below.

Throughout this section, write a position in nondecreasing order as
\[
 x=(a,b,c,d,e,f),\qquad 0\leq a\leq b\leq c\leq d\leq e\leq f,
\]
and define
\begin{align}
 S&=a+b+c+d+e+f,&
 H&=\left\lfloor\frac{S}{2}\right\rfloor, \label{eq:r6-SH}\\
 \epsilon&=(d-c)\bmod 2,&
 r&=a+d-e, \label{eq:r6-epsr}\\
 L&=b+d+e,&
 U&=a+b+2d-\epsilon, \label{eq:r6-LA}\\
 C&=\max(L,U)=L+\max(0,r-\epsilon),&
 B&=\min(H,C). \label{eq:r6-tB}
\end{align}
The quantities \(C\), \(B\), and \(H\) retain their meanings from
Section~\ref{sec:formula}.  Naming the two branches \(L\) and \(U\)
allows us to track separately how a move changes their maximum.  We
use \(C\) only as the strategic threshold in the candidate formula; no bound
on the length of arbitrary play in terms of \(C\) is assumed.

All residues modulo \(2\) are taken in \(\{0,1\}\).  Let
\(\nu(x)=0\) for a \(P\)-position and \(\nu(x)=1\) for an
\(N\)-position, with the outcome determined by the cited classification.

In this notation, the assertion to be proved is
\begin{equation}
 \displaystyle
 R(x)=B-\bigl((B-\nu(x))\bmod 2\bigr).
  \label{eq:r6-main}
\end{equation}
For the calculations, we specify the two parity-rounding operations as
\[
 \operatorname{ev}(z)=2\left\lfloor\frac{z}{2}\right\rfloor,
 \qquad
 \operatorname{od}(z)
 =2\left\lfloor\frac{z-1}{2}\right\rfloor+1.
\]
They give the greatest even and greatest odd integer, respectively,
that do not exceed the integer \(z\).  Both are nondecreasing, so
rounding a minimum is the same as taking the minimum of the rounded
arguments.  We shall also repeatedly use
\[
 \operatorname{ev}(H-1)=\operatorname{od}(H)-1,
 \qquad
 \operatorname{od}(H-1)=\operatorname{ev}(H)-1.
\]

Let \(\rho(x)\) denote the right-hand side of
\eqref{eq:r6-main}.  We will verify the three defining recurrences
\begin{align}
 \rho(x)&=0 &&\text{if \(x\) is terminal}, \label{eq:r6-rec-terminal}\\
 \rho(x)&=1+\max_{x\to x'}\rho(x')
 &&\text{if \(x\) is a nonterminal \(P\)-position}, \label{eq:r6-rec-P}\\
 \rho(x)&=1+\min_{\substack{x\to x'\\x'\text{ is }P}}\rho(x')
 &&\text{if \(x\) is an \(N\)-position}. \label{eq:r6-rec-N}
\end{align}
Thus the \(P\)-case requires an upper bound of \(\rho(x)-1\) for
all options and an option attaining it, whereas the \(N\)-case
requires the corresponding lower bound and attainment among
\(P\)-options.  Since every move decreases \(S\) by two, these
verifications and the terminal case identify \(\rho\) with Smith
remoteness by induction on \(S\).

\subsection{Gap coordinates and the established outcome classification}
\label{subsec:r6-gaps}

The differences between consecutive pile sizes make both parity and
move feasibility easier to see.  Introduce the nonnegative gaps
\[
 q_1=a,\quad q_2=b-a,\quad q_3=c-b,\quad
 q_4=d-c,\quad q_5=e-d,\quad q_6=f-e.
\]
In these coordinates, \(r=q_1-q_5\) and
\(\epsilon=q_4\bmod2\).  Thus \(r\) compares the smallest pile
with the gap between the fourth and fifth piles.  The other signed
quantity needed for the classification is
\[
 s=a-b+c-d-e+f=q_6-q_2-q_4,
 \qquad h=\left\lfloor\frac{s}{2}\right\rfloor.
\]
Unlike the individual gaps, \(r\), \(s\), and \(h\) may be negative.
The identity \(S=2L+s\) gives the useful relation
\begin{equation}
 H=L+h.
 \label{eq:r6-HLh}
\end{equation}
It allows us to compare the token bound \(H\) with the branches of
\(C\) without carrying all six pile sizes through each calculation.

Define the parity condition
\begin{equation}
 E:\qquad q_2\equiv q_4\equiv r\equiv0\pmod2.
 \label{eq:r6-E}
\end{equation}
For even \(S\), the known classification states that a position is
\(P\) if and only if \(E\) holds.  Since a move preserves the parity
of \(S\), this already describes the outcomes of every successor in
the even-total part of the proof.

For odd \(S\), the classification also depends on a comparison of
the signed quantities.  Define
\begin{align}
 \mathcal A&=\{x:h\geq\max(0,r)\}, \label{eq:r6-regionA}\\
 \mathcal W&=\{x:h=r-1\geq0,\ \epsilon=1\}. \label{eq:r6-regionW}
\end{align}
Within \(\mathcal A\), a position is \(P\) exactly when \(E\)
holds.  Outside \(\mathcal A\), it is \(P\) exactly when \(H\)
is even and the position does not belong to \(\mathcal W\).  The set
\(\mathcal W\) is therefore a boundary exception to the usual
outside-region rule, and all its positions are \(N\).

To verify that this is the classification in \cite{CGKPV}, its
auxiliary comparison can be written as
\[
 T=\min(s,s-2r+1).
\]
When \(S\) is odd, so is \(s\), and we can state that \(s=2h+1\).
The two arguments of the minimum are then \(2h+1\) and
\(2(h-r+1)\).  It follows that the three alternatives \(T>0\),
\(T=0\), and \(T<0\) are, respectively,
\[
 h\geq\max(0,r),\qquad
 h=r-1\geq0,\qquad
 h<0\ \text{or}\ h\leq r-2.
\]
The reference uses \(E\) in the first alternative, the additional
condition \(\epsilon=0\) in the second, and the condition
\(S\equiv1\pmod4\) in the second and third.  Since
\(S=2H+1\), the last condition is equivalent to \(H\) being even.
This gives precisely the region description above, including the
exclusion of \(\mathcal W\).

Two elementary parity identities will be used frequently:
\begin{equation}
 L\equiv q_2+r\pmod2,\qquad
 U\equiv q_2+\epsilon\pmod2.
 \label{eq:r6-cap-parities}
\end{equation}
In particular, both branches, and hence \(C\), are even whenever
\(E\) holds.  This is why the final parity rounding disappears at
many of the \(P\)-positions encountered below.

The same region split also determines which argument of \(B\) is
smaller when \(S\) is odd.  Within \(\mathcal A\),
\[
 h\geq\max(0,r)\geq\max(0,r-\epsilon),
\]
and therefore \(H\geq C\), so \(B=C\).  Outside \(\mathcal A\),
either \(h<0\), which gives \(H<L\leq C\), or
\(0\leq h<r\).  In the latter case,
\[
 r-\epsilon\geq r-1\geq h,
\]
so \(H\leq C\) again.  Thus \(B=H\) outside the region, although
equality \(H=C\) is possible on its boundary.  Combining these
comparisons with the outcome classification reduces the odd-total
candidate to
\begin{equation}
 \rho(x)=
 \begin{cases}
  C,&x\in\mathcal A\cap E,\\
  \operatorname{od}(C),&x\in\mathcal A\setminus E,\\
  H-1,&x\in\mathcal W,\ H\text{ even},\\
  H,&\text{otherwise}.
 \end{cases}
 \label{eq:r6-odd-candidate}
\end{equation}
The distinction between the last two lines is the only exceptional
rounding behavior outside \(\mathcal A\), and the crossing lemma
below will explain why it is required by optimal play.

\subsection{Move algebra and the complete parity table}
\label{subsec:r6-move-algebra}

The first lemma makes precise the convention used to describe moves
in sorted coordinates.  It is important at positions with equal
piles, where a formally named pair need not itself preserve sorted
order, even though relabelling the selected piles within their
equal-valued blocks gives a sorted representative.

\begin{lemma}[Sorted representatives of legal moves]
\label{lem:r6-sorted-moves}
Let \(x=(x_1,\ldots,x_6)\) be a nondecreasing vector of nonnegative
integers.  Every legal option of \(x\), after sorting, can be obtained
by selecting two positive coordinates such that the selected entries
in each block of equal coordinates form an initial segment of that
block.  Conversely, every such selection gives a legal successor
that is already sorted.  Equivalently, its indicators
\(\delta_i\in\{0,1\}\) satisfy
\[
 \sum_{i=1}^6\delta_i=2,\qquad
 \delta_i=0\ \text{if }x_i=0,\qquad
 \delta_i\geq\delta_{i+1}\ \text{if }x_i=x_{i+1}\quad(1\leq i<6).
\]
\end{lemma}

\begin{proof}
Within any equal-valued block, only the number of decremented entries
affects the resulting multiset of pile sizes.  We may therefore
decrement the first required entries of each block without changing
the sorted option.  Inside a block, those entries become one smaller
than the entries left unchanged, so their order is correct.  Across
two adjacent blocks with values \(u<v\), integrality gives
\(u\leq v-1\); even a decremented entry of the later block is
therefore no smaller than any entry of the preceding block.  This
proves that the chosen representative remains sorted.  Conversely,
the stated selection decrements exactly two positive entries, so it
is legal, and the same order argument shows that no subsequent
sorting is needed.  The indicator conditions express precisely this
initial-segment requirement together with legality.
\end{proof}

We write \(af\), for example, for the move that decrements \(a\)
and \(f\).  Such notation describes a formal pair of coordinates;
when we use a pair as an actual move, we shall also check that its
entries are positive and that it respects
Lemma~\ref{lem:r6-sorted-moves}.
Let \(\delta_a,\ldots,\delta_f\) be the indicators of the selected
coordinates, exactly two of which are one, and let
\[
 \ell=\delta_b+\delta_d+\delta_e,\qquad
 \eta=\delta_e-\delta_a-\delta_d.
\]
Primes will always refer to the successor.  Substitution into the
definitions gives
\begin{align}
 H'&=H-1,& L'&=L-\ell,&
 h'&=h+\ell-1,&r'&=r+\eta, \label{eq:r6-move-basic}\\
 \epsilon'&=(\epsilon+\delta_c-\delta_d)\bmod2. &&
 \label{eq:r6-move-epsilon}
\end{align}
The first identity is independent of the selected pair.  The others
record which branches of the strategic threshold change and whether a
move can cross the boundary of \(\mathcal A\).

For a source satisfying \(E\), we have \(\epsilon=0\), and hence
\[
 L'\leq L,\qquad
 U'=U-\delta_a-\delta_b-2\delta_d-\epsilon'\leq U.
\]
Taking the larger branch on each side gives
\begin{equation}
 E\quad\Longrightarrow\quad C'\leq C
 \quad\text{for every option}.
 \label{eq:r6-E-decrease}
\end{equation}
This monotonicity will supply the upper bound at \(P\)-positions
whose outcome is governed by \(E\).  The complementary comparison
for moves into \(E\), together with the existence of an attaining
move, is the content of the next lemma.

\begin{lemma}[Bounds and attaining moves into \(E\)]
\label{lem:r6-E-options}
Let \(x=(a,b,c,d,e,f)\) be a sorted nonnegative six-pile position.
Every legal move \(x\to x'\) whose sorted successor satisfies
\(E\) obeys
\begin{equation}
 x'\in E\quad\Longrightarrow\quad
 C'\geq\operatorname{od}(C)-1.
 \label{eq:r6-E-successor-bound}
\end{equation}
If \(x\notin E\), and either \(S\) is even or \(S\) is odd
with \(x\in\mathcal A\), there is a legal move to a successor
satisfying \(E\) for which equality holds.  Such a move can be
chosen from the final column of Table~\ref{tab:r6-parity-pairs}.
In the odd-total case, the chosen successor also belongs to
\(\mathcal A\).
\end{lemma}

\begin{proof}
Define the source parity triple and the surplus
\[
 p=(q_2\bmod2,\epsilon,r\bmod2),\qquad
 \Delta=C'-\bigl(\operatorname{od}(C)-1\bigr).
\]
The target value \(\od(C)-1\) is even.  Thus a
nonnegative surplus means that entering \(E\) does not reduce the
strategic threshold farther than the required winning-move bound, whereas a zero
surplus provides an equality choice.  Table~\ref{tab:r6-parity-pairs}
lists all pairs whose successor satisfies \(E\); the indicator
\(\mathbf1_{\{Q\}}\) is one when the statement \(Q\) is true and zero otherwise.

\Needspace{14\baselineskip}
\begin{center}
\begin{minipage}{\linewidth}
\captionsetup{hypcap=false}
\captionof{table}{Moves into \(E\), with
\(\Delta=C'-(\od(C)-1)\).}
\label{tab:r6-parity-pairs}
\small
\begin{tabularx}{\linewidth}{@{}c>{\raggedright\arraybackslash}X>{\raggedright\arraybackslash}p{0.32\linewidth}@{}}
\toprule
Source \(p\)&Pairs into \(E\), with their \(\Delta\)&
Equality pair used below\\
\midrule
\(001\)&\(ab:0,\quad cd:0,\quad ef:2\mathbf1_{\{r>0\}}\)&
\(ab\) if \(a>0\); otherwise \(ef\)\\
\(010\)&\(cf:2,\quad de:0\)&\(de\)\\
\(011\)&\(ce:2\mathbf1_{\{r>0\}},\quad df:0\)&\(df\)\\
\(100\)&\(ae:0,\quad bf:0\)&\(bf\)\\
\(101\)&\(af:2\mathbf1_{\{r<0\}},\quad be:0\)&
\(be\) if \(q_5>0\); otherwise \(af\)\\
\(110\)&\(ad:0,\quad bc:2\mathbf1_{\{r>0\}}\)&
\(ad\) if \(a>0\); otherwise \(bc\)\\
\(111\)&\(ac:2,\quad bd:0\)&\(bd\)\\
\bottomrule
\end{tabularx}
\end{minipage}
\end{center}

Table~\ref{tab:r6-parity-pairs} accounts for all fifteen coordinate
pairs.  No pair takes
the parity triple \(000\) into \(E\), which is consistent with the
fact that positions satisfying \(E\) cannot move to another such
position in the even-total game.  To check the source triple for any
row, the condition \(x'\in E\) is equivalent to
\[
 p=\bigl(
  (\delta_a+\delta_b)\bmod2,\
  (\delta_c+\delta_d)\bmod2,\
  (\delta_a+\delta_d+\delta_e)\bmod2
 \bigr).
\]
\Needspace{8\baselineskip}
For the numerical entries, \(\epsilon'=0\), so setting
\[
 \alpha=\delta_a+\delta_b+2\delta_d-\epsilon
\]
gives the two-branch comparison
\begin{equation}
 \begin{aligned}
 C'&=L+\max(-\ell,r-\epsilon-\alpha),\qquad
 C=L+\max(0,r-\epsilon),\\
 L&\equiv q_2+r\pmod2.
 \end{aligned}
 \label{eq:r6-table-check}
\end{equation}
These identities verify every entry without any additional game
assumption.  For example, in row \(001\), both \(L\) and \(r\)
are odd.  The pairs \(ab\) and \(cd\) have
\((\ell,\alpha)=(1,2)\), giving zero surplus for either sign of
\(r\).  The pair \(ef\) has \((\ell,\alpha)=(1,0)\), giving
zero surplus when \(r<0\) and surplus two when \(r>0\).
In row \(010\), both \(L\) and \(r\) are even; the pairs
\(cf\) and \(de\) have \((\ell,\alpha)=(0,-1)\) and
\((2,1)\), respectively, giving surpluses two and zero.  Substitution
of the remaining pairs into the same formula yields the other five
rows.  Since every displayed surplus is nonnegative, this proves
\eqref{eq:r6-E-successor-bound} for every legal move into \(E\).

For equality to be useful, its pair must be a legal move.  We now
check this for every row in the two situations where the table will
be used: even \(S\), and odd \(S\) with \(x\in\mathcal A\).
In row \(001\), \(ab\) is sorted and legal whenever \(a>0\).
If \(a=0\), then \(r=-q_5\) is negative and odd, so \(q_5>0\).
The fallback \(ef\) is therefore legal, and the negative sign of
\(r\) makes its surplus zero.

In row \(010\), the odd gap \(q_4\) gives \(d>c\), so
\(de\) is legal, including the case \(d=e\) where both equal
coordinates are decremented.  In row \(011\), the same gap makes
\(d\) available for \(df\); this pair is sorted and legal once
\(q_6>0\).  In row \(100\), the odd gap \(q_2\) gives
\(b>a\), so \(bf\) is legal under the same condition \(q_6>0\).

In row \(101\), the inequality \(b>a\) makes \(be\) legal if
\(q_5>0\).  If that gap is zero, then \(r=a\) is positive and
odd, and the fallback \(af\) has zero surplus; it is legal provided
\(q_6>0\).  In row \(110\), the gap \(q_4>0\) makes
\(ad\) legal when \(a>0\).  If \(a=0\), then \(b>a\) and
\(r=-q_5\leq0\), so \(bc\) is legal and its surplus is zero.
Finally, row \(111\) has both \(b>a\) and \(d>c\), which makes
\(bd\) legal directly.

It remains to supply the positivity of \(q_6\) used in three rows.
For even \(S\), the quantity \(s=q_6-q_2-q_4\) is even, so
\[
 q_6\equiv q_2+q_4\pmod2.
\]
In rows \(011\), \(100\), and \(101\), this forces \(q_6\)
to be odd, and hence positive.  For odd \(S\) within
\(\mathcal A\), the condition \(h\geq0\) instead gives
\begin{equation}
 q_6=2h+1+q_2+q_4>0.
 \label{eq:r6-q6-positive}
\end{equation}
Thus all the equality choices in Table~\ref{tab:r6-parity-pairs}
are legal under the stated hypotheses.  When \(S\) is odd and
\(x\in\mathcal A\), we must also show that the chosen successor
remains in \(\mathcal A\).  Table~\ref{tab:r6-E-region-moves}
records the necessary changes in the region coordinates.

\Needspace{11\baselineskip}
\begin{center}
\begin{minipage}{\linewidth}
\captionsetup{hypcap=false}
\captionof{table}{Changes in \((h,r)\) for the equality choices in
Table~\ref{tab:r6-parity-pairs}.}
\label{tab:r6-E-region-moves}
\centering
\begin{tabular}{@{}cc@{\qquad}cc@{}}
\toprule
Pair&\((h',r')\)&Pair&\((h',r')\)\\
\midrule
\(ab\)&\((h,r-1)\)&\(ef\)&\((h,r+1)\)\\
\(de\)&\((h+1,r)\)&\(df\)&\((h,r-1)\)\\
\(bf\)&\((h,r)\)&\(be\)&\((h+1,r+1)\)\\
\(af\)&\((h-1,r-1)\)&\(ad\)&\((h,r-2)\)\\
\(bc\)&\((h,r)\)&\(bd\)&\((h+1,r-1)\)\\
\bottomrule
\end{tabular}
\end{minipage}
\end{center}
For \(ab,de,df,bf,be,ad,bc,bd\), the inequality
\(h'\geq\max(0,r')\) follows directly from
\(h\geq\max(0,r)\).  There are two fallback choices for which
the source condition from the parity table is also needed.  The move
\(ef\) is used only when \(a=0\) in row \(001\); then
\(r=-q_5\leq-1\), so \(r+1\leq0\) and \(h'=h\geq0\).
The move \(af\) is used only when \(q_5=0\) in row \(101\);
then \(r=a\geq1\), and \(h\geq r\) implies
\(h-1\geq r-1\geq0\).  These two moves therefore stay in
\(\mathcal A\) as well.
Since each selected pair has zero surplus, the legality and region
checks prove both attainment assertions of the lemma.
\end{proof}

\subsection{Even total}
\label{subsec:r6-even}

The even-total case is the first application of the two bounds just
proved.  Its outcome test is purely the parity condition \(E\), so
there is no region boundary to consider.

\paragraph{Winning positions: the minimum recurrence.}
Suppose first that \(S\) is even and \(x\) is \(N\).  The
candidate can be written as
\[
 \rho(x)=\min\bigl(\operatorname{od}(H),\operatorname{od}(C)\bigr).
\]
Every \(P\)-successor satisfies \(E\), and hence has even \(C'\).
Using Lemma~\ref{lem:r6-E-options} and \(H'=H-1\), we obtain
\begin{align*}
 \rho(x')
 &=\min\bigl(\operatorname{ev}(H-1),C'\bigr)\\
 &\geq\min\bigl(\operatorname{od}(H)-1,
                \operatorname{od}(C)-1\bigr)
 =\rho(x)-1.
\end{align*}
This establishes the lower bound on all winning choices.  The legal
equality pair in Table~\ref{tab:r6-parity-pairs}, whose existence is
part of Lemma~\ref{lem:r6-E-options}, has
\(C'=\operatorname{od}(C)-1\), and therefore attains equality in
the displayed minimum as well.  No other move to a \(P\)-position
can lead to a smaller candidate value.  This is precisely
\eqref{eq:r6-rec-N}.

\paragraph{Losing positions: the maximum recurrence.}
Now suppose that \(S\) is even and \(x\) is \(P\).  Then
\(E\) holds, \(C\) is even, and
\[
 \rho(x)=\min\bigl(\operatorname{ev}(H),C\bigr).
\]
Every successor is \(N\).  The monotonicity
\eqref{eq:r6-E-decrease} gives
\begin{align}
 \rho(x')
 &=\min\bigl(\operatorname{od}(H-1),\operatorname{od}(C')\bigr)
 \notag\\
 &\leq\min\bigl(\operatorname{ev}(H)-1,C-1\bigr)
 =\rho(x)-1.
 \label{eq:r6-even-P-upper}
\end{align}
To show that the losing player can delay for this long, rather than
being forced to finish sooner, we must find a successor attaining the
bound.  The following cases cover every nonterminal source.

If \(a>0\), use \(af\) when \(q_6>0\), and use \(ae\) when
\(q_6=0\) but \(q_5>0\).  The positive gaps make these moves
sorted and legal.  For \(af\), the branches become \(L'=L\) and
\(U'=U-1\); for \(ae\), both branches decrease by one.  Thus
each choice has \(C'\geq C-1\), which is enough because
\(\rho(x)\leq C\).

If \(a>0\) and both \(q_6=q_5=0\), use \(ab\), which is
legal because the first two piles are positive.  The strategic threshold \(C\)
can decrease by more than one in this case, but the token bound is
the relevant comparison.  Indeed,
\[
 h=-\frac{q_2+q_4}{2}\leq0,\qquad H\leq L,
\]
while \(L'=L-1\).  Consequently
\[
 C'\geq L-1\geq\rho(x)-1.
\]

Suppose instead that \(a=0\).  Then \(r=-q_5\leq0\), so
\(C=L\).  We choose the first applicable row in
Table~\ref{tab:r6-even-P-moves}, which records the first positive
part of the sorted position and, where necessary, the availability
of the final gap.

\Needspace{10\baselineskip}
\begin{center}
\begin{minipage}{\linewidth}
\captionsetup{hypcap=false}
\captionof{table}{Equality moves for even-total \(P\)-positions
with \(a=0\).}
\label{tab:r6-even-P-moves}
\centering
\begin{tabular}{@{}lc@{}}
\toprule
Condition&Move\\
\midrule
\(q_2>0\)&\(bc\)\\
\(q_2=0,\ q_3>0\)&\(cd\)\\
\(q_2=q_3=0,\ q_4>0,\ q_6>0\)&\(df\)\\
\(q_2=q_3=q_6=0,\ q_4>0\)&\(de\)\\
\(q_2=q_3=q_4=0,\ q_5>0\)&\(ef\)\\
\bottomrule
\end{tabular}
\end{minipage}
\end{center}

If none of these conditions applies, then \(e=0\) and the position
is terminal.  The first move is legal because \(b>a\), the second
because \(c>b\), the third because both \(d>c\) and \(f>e\),
the fourth because \(d>c\), and the fifth because \(e>d\).
These strict inequalities ensure both positivity and sorted order,
including any equalities between the two coordinates decremented
together.

All listed moves except \(de\) have \(L'=L-1\), so they satisfy
\(C'\geq L-1\geq\rho(x)-1\).  In the \(de\) case, the
positive gap \(q_4\) is even because \(E\) holds, and
\[
 H=L-\frac{q_4}{2}\leq L-1.
\]
Since \(L\) is even, rounding \(H\) to an even integer gives
\[
 \rho(x)=\operatorname{ev}(H)\leq L-2=L'.
\]
Thus this last choice also has \(C'\geq\rho(x)-1\), despite
decreasing \(L\) by two.

For every selected move, the other argument of \(B'\) satisfies
\(H'=H-1\geq\rho(x)-1\).  Hence
\(B'\geq\rho(x)-1\).  The target \(\rho(x)-1\) is odd and
the successor is \(N\), so rounding \(B'\) to an odd integer
cannot take its candidate value below this target.  Together with
\eqref{eq:r6-even-P-upper}, this forces equality and proves
\eqref{eq:r6-rec-P} for even \(S\).

\subsection{Odd total: positions in \texorpdfstring{\(\mathcal A\)}{A}}
\label{subsec:r6-odd-A}

Within \(\mathcal A\), the strategic threshold controls the candidate:
\(B=C\).  At a winning position in this region,
Lemma~\ref{lem:r6-E-options} supplies an equality move into \(E\)
that stays in the region.  To verify the minimum recurrence, we also
compare it with possible \(P\)-options that leave the region.

\paragraph{Winning positions in \(\mathcal A\).}
Here \(E\) fails and \(\rho(x)=\operatorname{od}(C)\).  If a
\(P\)-successor remains in \(\mathcal A\), it satisfies \(E\),
and \eqref{eq:r6-E-successor-bound} gives
\[
 \rho(x')=C'\geq\operatorname{od}(C)-1.
\]
If a \(P\)-successor leaves \(\mathcal A\), its value is instead
\(\rho(x')=H'=H-1\) by \eqref{eq:r6-odd-candidate}.  Indeed, a
\(P\)-successor cannot be one of the exceptional \(N\)-positions
in \(\mathcal W\).  Since \(H\geq C\) at the source, this
second kind of successor also has value at least
\(\operatorname{od}(C)-1\).  Thus the required lower bound holds
for every \(P\)-option, regardless of which region it enters.

Lemma~\ref{lem:r6-E-options} supplies a legal equality move whose
successor lies in \(\mathcal A\cap E\).  There is no further
rounding at that successor, so
\[
 \rho(x')=C'=\operatorname{od}(C)-1=\rho(x)-1.
\]
This supplies the attaining winning move and proves
\eqref{eq:r6-rec-N} in this region.

\paragraph{Losing positions in \(\mathcal A\).}
Here \(E\) holds and \(\rho(x)=C\).  Every successor is \(N\),
and \eqref{eq:r6-E-decrease} gives
\[
 \rho(x')\leq B'\leq C'\leq C.
\]
Because \(\rho(x')\) is odd whereas \(C\) is even, the last
inequality improves to \(\rho(x')\leq C-1\).  This provides the
upper bound on how long the losing player can delay.

For equality, \eqref{eq:r6-q6-positive} guarantees that \(q_6>0\).
At a nonterminal position, use \(af\) if \(a>0\).  If \(a=0\),
use the first applicable row of Table~\ref{tab:r6-odd-P-moves}.

\Needspace{10\baselineskip}
\begin{center}
\begin{minipage}{\linewidth}
\captionsetup{hypcap=false}
\captionof{table}{Equality moves for odd-total \(P\)-positions
in \(\mathcal A\) with \(a=0\), in order of priority.}
\label{tab:r6-odd-P-moves}
\centering
\begin{tabular}{@{}lc@{}}
\toprule
Condition&Move\\
\midrule
\(q_2>0\)&\(bc\)\\
\(q_3>0\)&\(cd\)\\
\(q_4>0\)&\(df\)\\
\(q_5>0\)&\(ef\)\\
\bottomrule
\end{tabular}
\end{minipage}
\end{center}
\Needspace{6\baselineskip}
If none applies, then \(e=0\) and the position is terminal.  The
stated positive gaps, together with \(q_6>0\) for \(af\) and
\(df\), ensure that each selected pair is positive and sorted.
The \(af\) move has \(L'=L\) and \(U'=U-1\), so
\(C'\geq C-1\).  For every choice with \(a=0\), we have
\(C=L\) and \(L'=L-1\), giving the same bound.

Finally, \(H'=H-1\geq C-1\), because the source lies in
\(\mathcal A\).  Both arguments of \(B'\) are therefore at
least \(C-1\), and rounding to the successor's odd parity cannot
lower its value below this odd target.  The upper bound already
proved forces \(\rho(x')=C-1\), which establishes
\eqref{eq:r6-rec-P}.

\subsection{Odd total: the crossing lemma}
\label{subsec:r6-crossing}

For positions outside \(\mathcal A\), the candidate is normally
the token bound \(H\).  A move that remains outside the region
therefore has a readily determined value.  The possible difficulty
is a move into a \(P\)-position inside \(\mathcal A\), where
the value is \(C'\) instead.  The next calculation shows exactly
how these two values compare, and in doing so accounts for the
exceptional boundary set \(\mathcal W\).

\begin{lemma}[Crossing into \(\mathcal A\cap E\)]
\label{lem:r6-crossing}
Let \(x\) be a sorted nonnegative six-pile position with odd total
\(S\), and let \(x\to x'\) be a legal move, with the successor
also written in sorted order.  Suppose that
\(x\notin\mathcal A\) and \(x'\in\mathcal A\cap E\).
Then
\begin{equation}
 H'-C'=
 \begin{cases}
  1,&x\in\mathcal W\text{ and }H\text{ is even},\\
  0,&\text{otherwise}.
 \end{cases}
 \label{eq:r6-crossing-lemma}
\end{equation}
Moreover, the source \(x\) is an \(N\)-position.
\end{lemma}

\begin{proof}
Use the sorted representative guaranteed by
Lemma~\ref{lem:r6-sorted-moves}.  Since the successor satisfies
\(E\), we have \(\epsilon'=0\), and hence
\begin{equation}
 D=H'-C'=h'-\max(0,r').
 \label{eq:r6-crossing-D}
\end{equation}
Membership of the successor in \(\mathcal A\) ensures \(D\geq0\).
The source parity \(p\) is determined by the selected pair, exactly
as in Table~\ref{tab:r6-parity-pairs}.  The complete list of
algebraically possible crossings appears in
Table~\ref{tab:r6-crossing}; every legal crossing under the lemma's
hypotheses must occur in this list.

\Needspace{17\baselineskip}
\begin{center}
\begin{minipage}{\linewidth}
\captionsetup{hypcap=false}
\captionof{table}{Algebraic cases for a crossing from outside
\(\mathcal A\) into \(\mathcal A\cap E\).}
\label{tab:r6-crossing}
\small
\begin{tabularx}{\linewidth}{@{}cc>{\raggedright\arraybackslash}Xc@{}}
\toprule
Pair&Source \(p\)&Conditions for crossing&\(D\)\\
\midrule
\(ab\)&\(001\)&\(h=r-1\geq0\)&\(0\)\\
\(cd\)&\(001\)&\(h=r-1\geq0\)&\(0\)\\
\(ad\)&\(110\)&\(h=r-2\geq0\)&\(0\)\\
\(ad\)&\(110\)&\(h=r-1\geq0\)&\(1\)\\
\(bd\)&\(111\)&
\(h=-1,\ r\leq1\), or \(h=r-2\geq0\)&\(0\)\\
\(bd\)&\(111\)&\(h=r-1\geq0\)&\(1\)\\
\(be\)&\(101\)&\(h=-1,\ r\leq-1\)&\(0\)\\
\(de\)&\(010\)&
\(h=-1,\ r\leq0\), or \(h=r-1\geq0\)&\(0\)\\
\(df\)&\(011\)&\(h=r-1\geq0\)&\(0\)\\
\bottomrule
\end{tabularx}
\end{minipage}
\end{center}

We verify exhaustiveness before drawing any conclusion from
Table~\ref{tab:r6-crossing}.  The eight coordinate pairs in
Table~\ref{tab:r6-noncrossing} cannot enter \(\mathcal A\) from
outside it, as their transformations show.

\Needspace{10\baselineskip}
\begin{center}
\begin{minipage}{\linewidth}
\captionsetup{hypcap=false}
\captionof{table}{Pairs that cannot enter \(\mathcal A\) from
outside it.}
\label{tab:r6-noncrossing}
\centering
\begin{tabular}{@{}cc@{}}
\toprule
Pairs&\((h',r')\)\\
\midrule
\(ac,\ af\)&\((h-1,r-1)\)\\
\(ae,\ bc,\ bf\)&\((h,r)\)\\
\(ce,\ ef\)&\((h,r+1)\)\\
\(cf\)&\((h-1,r)\)\\
\bottomrule
\end{tabular}
\end{minipage}
\end{center}
Each transformation preserves \(h<\max(0,r)\).  The unchanged
pair of coordinates clearly does so; increasing \(r\) or decreasing
\(h\) cannot repair the failed inequality either.  For the remaining
transformation \((h-1,r-1)\), if \(r\leq0\) then \(h<0\)
and \(h-1<0\); if \(r\geq1\), then \(h<r\) and hence
\(h-1<r-1=\max(0,r-1)\).  This excludes all eight pairs and
leaves precisely the seven pair types in Table~\ref{tab:r6-crossing}.

For \(ab\), \(cd\), and \(df\), the transformation is
\((h',r')=(h,r-1)\).  To enter \(\mathcal A\), the unchanged
\(h\) must be nonnegative.  Since the source is outside, we have
\(h<r\); after the move we need \(h\geq r-1\).  Thus
\(h=r-1\geq0\), and substitution gives \(D=0\).

For \(ad\), the transformation is \((h,r-2)\), and its source
row \(110\) has even \(r\).  Crossing requires \(h\geq0\),
\(h<r\), and \(h\geq\max(0,r-2)\).  Since the positive
even integer \(r\) is at least two, these conditions leave exactly
\(h=r-2\) and \(h=r-1\), giving \(D=0\) and \(D=1\),
respectively.

For \(bd\), the transformation is \((h+1,r-1)\), and \(r\)
is odd.  If \(h<0\), nonnegativity of \(h+1\) forces
\(h=-1\); the crossing inequality then requires \(r\leq1\)
and gives \(D=0\).  If \(h\geq0\), the source condition is
\(h<r\), while entering the region requires \(h\geq r-2\).
The possible values are \(h=r-2\geq0\), with \(D=0\), and
\(h=r-1\geq0\), with \(D=1\).  This also includes the
boundary case \(r=1,h=0\) in the second alternative.

For \(be\), the transformation is \((h+1,r+1)\), again with
odd \(r\).  Crossing is impossible when \(h\geq0\), since the
source would require \(h<r\) but the successor would require
\(h\geq r\).  When \(h<0\), the only possibility is
\(h=-1\) and \(r\leq-1\), which gives \(D=0\).
Finally, \(de\) has transformation \((h+1,r)\) with even \(r\).
For \(h<0\), crossing requires \(h=-1\) and \(r\leq0\);
for \(h\geq0\), it requires \(h=r-1\geq0\).  In either
case \(D=0\).  These calculations establish every row of the table,
including the cases in which the signed quantities \(h\) or \(r\)
are negative.

Table~\ref{tab:r6-crossing} shows that \(D\) can only be zero or
one.  Its relation
to the source outcome can be seen without further case assumptions:
the successor satisfies \(E\), so \(C'\) is even, and
\(H'=H-1\).  Thus \(D=0\) forces \(H\) to be odd, whereas
\(D=1\) forces \(H\) to be even.  Equivalently, these parities
follow by substituting the rows into
\[
 H\equiv q_2+r+h\pmod2,
\]
which comes from \eqref{eq:r6-HLh} and
\eqref{eq:r6-cap-parities}.  The two rows with \(D=1\), namely
the indicated \(ad\) and \(bd\) crossings, both have
\(h=r-1\geq0\) and \(\epsilon=1\).  Their sources therefore
belong to \(\mathcal W\).  Conversely, a crossing from
\(\mathcal W\) with even \(H\) cannot have \(D=0\).

This proves \eqref{eq:r6-crossing-lemma}.  The source of every such
crossing is \(N\): in the zero case it is
outside \(\mathcal A\) with odd \(H\), and in the one case it
is in the excluded boundary set \(\mathcal W\).  Both conclusions
follow from the established outcome classification, proving the
remaining assertion of the lemma.
\end{proof}

In addition to identifying the source outcome,
Lemma~\ref{lem:r6-crossing} determines the exact candidate value of
every \(P\)-successor that crosses into \(\mathcal A\).  This
will identify the minimum in the remaining winning cases.

\subsection{Odd total: positions outside \texorpdfstring{\(\mathcal A\)}{A}}
\label{subsec:r6-odd-outside}

We can now complete the recurrence proof.  Lemma~\ref{lem:r6-crossing} handles
all winning moves that enter \(\mathcal A\), while a separate
construction will give a delaying move that stays outside it at each
losing position.

\paragraph{Winning positions outside \(\mathcal A\).}
First suppose that \(H\) is odd.  Then the source is \(N\) and
\(\rho(x)=H\).  Any \(P\)-successor outside \(\mathcal A\)
has \(\rho(x')=H'=H-1\).  A \(P\)-successor inside
\(\mathcal A\) must lie in \(E\), and Lemma~\ref{lem:r6-crossing} gives
\(C'=H'\), so this successor has the same value \(H-1\).
Consequently every \(P\)-successor, whichever side of the boundary
it occupies, has value \(\rho(x)-1\).  At least one exists because
the established outcome classification identifies the source as
\(N\).  The minimum recurrence follows immediately.

The remaining \(N\)-positions outside \(\mathcal A\) have
\(x\in\mathcal W\) and even \(H\).  Their candidate value is
\(\rho(x)=H-1\), and the successor's token bound
\(H'=H-1\) is odd.  No successor outside \(\mathcal A\) can
be \(P\), because a \(P\)-position outside the region must have
an even token bound.  Every \(P\)-successor must therefore cross
into \(\mathcal A\cap E\), where the exceptional line of
Lemma~\ref{lem:r6-crossing} gives
\[
 \rho(x')=C'=H'-1=H-2=\rho(x)-1.
\]
Again at least one such successor exists by the known outcome theorem,
and all of them have the same required value.  This proves
\eqref{eq:r6-rec-N} for every remaining winning position and explains
why the source itself needs the one-unit correction in
\eqref{eq:r6-odd-candidate}.

\paragraph{Losing positions outside \(\mathcal A\).}
Here \(H\) is even, \(x\notin\mathcal W\), and
\(\rho(x)=H\).  Every successor is \(N\), and the token bound
alone gives
\[
 \rho(x')\leq B'\leq H'=H-1.
\]
It remains to find a legal successor that stays outside
\(\mathcal A\).  Such a successor has odd \(H'\), so
\eqref{eq:r6-odd-candidate} gives its value as exactly
\(H'=H-1\), whether or not it lies in \(\mathcal W\).  The
construction below is ordered: each paragraph assumes that the
earlier choices were unavailable.

If \(q_5>0\), use \(ef\).  The strict inequality \(e>d\)
makes the pair legal, and its transformation is
\((h',r')=(h,r+1)\).  Increasing \(r\) cannot make the failed
inequality \(h<\max(0,r)\) become membership in \(\mathcal A\).
If \(q_5=0\) but \(q_2>0\), use \(bc\).  This is legal
because \(b>a\), and it leaves \((h,r)\) unchanged, so it also
stays outside the region.

Now suppose that \(q_2=q_5=0\) and \(a>0\).  Then \(r=a>0\).
If \(q_6>0\), use the legal pair \(af\), which sends
\((h,r)\) to \((h-1,r-1)\).  Since \(h<r\) and \(r\geq1\),
\[
 h-1<\max(0,r-1),
\]
and the successor is outside \(\mathcal A\).  If \(q_6=0\),
use \(ab\), legal because \(a>0\).  In this subcase odd \(S\)
forces \(q_4\) to be odd, and
\[
 h=-\frac{q_4+1}{2}<0.
\]
The move has \(h'=h\), so its negative value keeps the successor
outside the region regardless of the change in \(r\).

The next case has \(a=q_2=q_5=0\).  Then \(r=0\), so being
outside \(\mathcal A\) means exactly \(h<0\).  If \(q_3>0\),
use \(cd\), legal because \(c>b\); it leaves \(h'=h<0\).
If \(q_3=0\) but \(q_6>0\), use \(df\).  To check that the
fourth pile can also be decremented while keeping the tuple sorted,
observe that \(q_6-q_4\) is odd and
\[
 h=\frac{q_6-q_4-1}{2}<0.
\]
An odd integer less than one is at most minus one, so these conditions
imply \(q_4>q_6>0\).  Hence both \(d>c\) and \(f>e\),
which proves legality.  This move again has \(h'=h<0\).

The only remaining form is
\[
 a=q_2=q_3=q_5=q_6=0,\qquad
 x=(0,0,0,q_4,q_4,q_4).
\]
Since \(S\) is odd, \(q_4\) is a positive odd integer.  The value
\(q_4=1\) would give \(H=1\), hence an \(N\)-position, contrary
to the present hypothesis.  Thus \(q_4\geq3\).  Use \(de\),
which is legal because \(d=q_4>c=0\); decrementing the first two
of the three equal positive piles follows our sorting convention.
For this move,
\[
 h'=h+1=-\frac{q_4-1}{2}<0,
\]
so the successor stays outside \(\mathcal A\) in the final case
as well.

We have now found a successor with
\(\rho(x')=H-1=\rho(x)-1\) at every nonterminal
\(P\)-position outside \(\mathcal A\).  Combined with the upper
bound for all successors, this proves \eqref{eq:r6-rec-P} and
completes the nonterminal case analysis.

\subsection{Terminal positions and completion of the induction}
\label{subsec:r6-completion}

A sorted position is terminal precisely when it has the form
\((0,0,0,0,0,f)\), because a move requires two distinct positive
piles.  At such a position,
\(L=U=C=B=0\), the outcome is \(P\), and the proposed value is
\(\rho(x)=0\).  This proves \eqref{eq:r6-rec-terminal}.
The candidate is also well defined and nonnegative away from the
terminal positions: there \(e\geq1\) and \(S\geq2\), so
\(L\geq1\), \(C\geq1\), and \(H\geq1\).  In particular,
rounding at an \(N\)-position yields a positive odd integer.

For every nonterminal \(P\)-position, we have bounded all successor
values from above by \(\rho(x)-1\) and exhibited a legal move
attaining that value.  For every \(N\)-position, we have bounded
all \(P\)-successor values from below by \(\rho(x)-1\) and
established the existence of an attaining winning move.  Hence
\eqref{eq:r6-rec-P} and \eqref{eq:r6-rec-N} hold throughout the
game.  Induction on the decreasing total \(S\), starting from the
terminal positions, now gives \(\rho(x)=R(x)\) for every six-pile
position, proving \eqref{eq:r6-main} and the six-pile case of
Theorem~\ref{thm:main-remoteness}.  The argument also shows why
the formula measures the optimal duration of play: the winner can
attain the stated minimum, and the loser can attain the stated
maximum, at every subsequent decision.
\hfill\(\square\)

\section*{Statement about AI usage} 

ChatGPT (GPT-6 Astra Pro) was used during the preparation of the manuscript to assist
with coding and exploratory computations. After using this tool, the authors reviewed, verified, and edited all generated outputs as needed and take full responsibility for the content of the paper.

\section*{Acknowledgments} 
This paper is an output of the research project (HSE-BR-2025-024) 
implemented as part of the Basic Research Program at HSE University.

\Needspace{20\baselineskip}

\end{document}